\documentclass[reqno]{amsart}
\usepackage[margin=1.15in]{geometry}
\usepackage{amsmath,amssymb,amsthm,mathtools,cite,enumitem,needspace}
\usepackage{hyperref}
\allowdisplaybreaks
\hypersetup{pdftitle={Boundary regularity without convexity and finite Morse index bounds},pdfauthor={Phuong Le}}
\newtheorem{theorem}{Theorem}[section]
\newtheorem{proposition}[theorem]{Proposition}
\newtheorem{corollary}[theorem]{Corollary}
\newtheorem{lemma}[theorem]{Lemma}
\theoremstyle{definition}\newtheorem{definition}[theorem]{Definition}
\newtheorem{example}[theorem]{Example}
\theoremstyle{remark}\newtheorem{remark}[theorem]{Remark}
\newcommand{\R}{\mathbb R}
\newcommand{\cK}{\mathcal K}\newcommand{\cC}{\mathcal C}\newcommand{\cH}{\mathcal H}
\newcommand{\ind}{\operatorname{ind}}\newcommand{\dist}{\operatorname{dist}}
\newcommand{\ud}{\,\mathrm{d}}\newcommand{\dd}{\,\mathrm{d}x}\newcommand{\dS}{\,\mathrm{d}S}
\newcommand{\fint}{\mathop{\,\rlap{--}\!\!\int}\nolimits}

\title[Boundary regularity without convexity]{Boundary regularity without convexity and finite Morse index bounds}

\author{Phuong Le}
\address{Phuong Le$^{1,2}$ (ORCID: 0000-0003-4724-7118)\newline
	$^1$Faculty of Economic Mathematics, University of Economics and Law, Ho Chi Minh City, Vietnam; \newline
	$^2$Vietnam National University, Ho Chi Minh City, Vietnam}
\email{phuongl@uel.edu.vn}


\begin{document}
\begin{abstract}
We establish global H\"older estimates for classical stable solutions
of $-\Delta u=f(u)$ with zero Dirichlet data on arbitrary bounded
$C^3$ domains in $\mathbb R^n$, $3\le n\le9$, for nondecreasing
$C^1$ reactions bounded below. When $f\ge0$, the estimate depends
only on the $L^1$ norm of the solution and removes convexity of the
reaction from the global theorem of Cabr\'e, Figalli, Ros-Oton, and
Serra. For $f\ge-M$, an additive term $M+f(0)^+$ suffices. In
particular, the extremal solution for every positive, nondecreasing,
superlinear $C^1$ reaction is classical in this dimensional range, without
convexity. The boundary argument combines a Green function estimate
on Whitney cells, strong compactness of the convex primitives of
monotone reactions, and a Jacobi estimate for the dilation derivative.
It does not require identification of a limiting reaction. We also
prove uniform global bounds for
solutions with bounded Morse index on star-shaped domains when the
reactions range over a compact family, are positive at zero, and
satisfy $tf(t)\ge qF(t)$ for large $t$, with $q>2n/(n-2)$.
Among $C^3$ domains, this extends Figalli and Zhang's theorem from
convex to star-shaped domains, as they anticipated, and to reactions
bounded below and solutions that need not be nonnegative.
On general $C^3$ domains, the finite-index bound follows from uniform
Dirichlet-energy and supercritical $L^q$ bounds. A localized Pohozaev
estimate and a boundary propagation argument exclude the energy
defects that a finite index permits.
\end{abstract}
\maketitle

\section{Introduction}
The global regularity theorem of Cabr\'e, Figalli, Ros-Oton, and
Serra \cite{CFRS} gives a H\"older bound for stable Dirichlet solutions
in dimensions at most nine. Its interior part requires only that the
reaction be nonnegative, whereas its boundary part also assumes
monotonicity and convexity of the reaction. Our first result removes
convexity from the boundary estimate. It also allows reactions bounded
below and solutions that need not be nonnegative.

\begin{theorem}[Global estimates for stable solutions]
\label{thm:stable-signed}\label{cor:CFRS-nonconvex}
Let $3\le n\le9$, and let $\Omega\subset\mathbb R^n$ be a bounded
domain of class $C^3$. There are $\alpha\in(0,1)$ and $C$, depending
only on $n$ and $\Omega$, with the following property. Let
$f\in C^1(\mathbb R)$ be nondecreasing, $f\ge-M$ for some $M\ge0$, and let
$u\in C^0(\overline\Omega)\cap C^2(\Omega)$ be a stable solution of
\[
 -\Delta u=f(u)\quad\text{in }\Omega,\qquad u=0\quad\text{on }\partial\Omega.
\]
Set $K=0$ if $f\ge0$, and $K=M+f(0)^+$ otherwise. Then
\begin{equation}\label{eq:stable-global}
 \|Du\|_{L^2(\Omega)}+\|u\|_{C^\alpha(\overline\Omega)}
 \le C\bigl(\|u\|_{L^1(\Omega)}+K\bigr).
\end{equation}
No convexity of $f$ or of $\Omega$ is assumed.
\end{theorem}

The nonnegative case has the same right-hand side as
\cite[Theorem 1.5]{CFRS}, for $C^1$ reactions. The bounded-below
case requires no supercritical growth assumption or compact family of
reactions. The additional term in \eqref{eq:stable-global} records
the signed error; it is not needed when $f\ge0$.

An application is the regularity of the minimal branch at its
extremal parameter.
\Needspace{12\baselineskip}
\begin{corollary}[Extremal solutions without convexity]
\label{cor:extremal-nonconvex}
Let $\Omega$ and $n$ be as in Theorem~\ref{thm:stable-signed}.
Suppose $f\in C^1([0,\infty))$ is positive and nondecreasing, and
$f(t)/t\to\infty$ as $t\to\infty$. Define
\[
 \lambda^*=\sup\{\lambda>0:\ -\Delta u=\lambda f(u)
       \text{ has a positive classical solution with }u|_{\partial\Omega}=0\}.
\]
Then $0<\lambda^*<\infty$. For $0<\lambda<\lambda^*$, let
$u_\lambda$ be the least positive classical solution. These solutions
are stable and increase with $\lambda$. Their limit
$u^*=\lim_{\lambda\uparrow\lambda^*}u_\lambda$ is bounded and is a
classical stable solution at $\lambda^*$. In fact
$u_\lambda\to u^*$ in $C^2(\overline\Omega)$.
\end{corollary}

This conclusion uses the stable classical approximants on the minimal
branch. We do not assert that an arbitrary stable weak solution with
a nonconvex reaction admits such an approximation. The latter
approximation problem is distinct from the a priori estimates proved
here.

Our second result concerns solutions of bounded Morse index.
Let $\Omega\subset\R^n$, $3\le n\le9$, be a bounded domain of
class $C^3$, star-shaped with respect to an interior point. We study classical solutions of
\begin{equation}\label{i:eq:PDE}
 -\Delta u=\lambda f(u)\quad\hbox{in }\Omega,\qquad
 u=0\quad\hbox{on }\partial\Omega,\qquad 0\le\lambda\le\Lambda,
\end{equation}
whose Morse index is at most $k$, and ask when $\sup_\Omega|u|$ is
bounded uniformly over a family of reactions. For nonnegative
reactions on convex domains the answer is due to Figalli and Zhang \cite{FZ}: if the
reactions form a compact family in $C^1_{\rm loc}$ of nonnegative,
nondecreasing functions, are uniformly positive at zero, and satisfy a
quantified supercritical inequality for their primitives, then
solutions of index at most $k$ are uniformly bounded. Convexity of the
reaction is not required. For domains of class $C^3$ we replace convexity of the domain by
star-shapedness and nonnegativity of the reaction by a uniform lower
bound. The theorem of \cite{FZ} assumes no boundary regularity, so
Theorem~\ref{thm:global} does not contain it for nonsmooth convex
domains.
The extension to smooth star-shaped domains was suggested in
\cite[Section 1.3.1]{FZ}. Theorem~\ref{thm:global} proves this extension
and at the same time allows the reaction to take negative values.

Fix a compact family $\mathcal K\subset C^1_{\rm loc}(\R)$ and
constants $M\ge0$, $c_0>0$, $t_0>0$, $\Lambda<\infty$, and $k\ge0$.
Assume, uniformly for $f\in\mathcal K$,
\begin{equation}\label{i:eq:H}
 f'\ge0,\qquad f\ge-M,\qquad f(0)\ge c_0,
\end{equation}
and
\begin{equation}\label{i:eq:super}
 tf(t)\ge qF(t)\quad(t\ge t_0),\qquad
 F(t)=\int_0^t f(s)\,\mathrm{d}s,\qquad q>2^*:=\frac{2n}{n-2}.
\end{equation}
An \emph{admissible solution} is a function
$u\in C^2(\Omega)\cap C^1(\overline\Omega)$ solving \eqref{i:eq:PDE}
for some $f\in\mathcal K$ with $\ind(u,\Omega)\le k$. The index is the
maximal dimension of a subspace of compactly supported smooth test
functions on which
\[
 Q_u(\xi)=\int_\Omega\bigl(|D\xi|^2-\lambda f'(u)\xi^2\bigr)
\]
is negative definite. Stability on an open subset means that this form
is nonnegative for every such test function supported in that subset.
For a classical solution it extends to test functions with zero trace
and compact support relative to the physical boundary whenever the
potential is bounded on their support.

\begin{theorem}[Uniform global bound on star-shaped domains]\label{thm:global}
Let $3\le n\le9$, and let $\Omega$ be a bounded $C^3$ domain,
star-shaped with respect to an interior point.
Under \eqref{i:eq:PDE}--\eqref{i:eq:super}, there is
$C=C(n,k,\Omega,\mathcal K,\Lambda,M,c_0,q,t_0)$ such that
\[
 \|u\|_{L^\infty(\Omega)}\le C
\]
for every admissible solution. Neither nonnegativity of $u$ nor
convexity of $f$ or of $\Omega$ is assumed.
\end{theorem}

\Needspace{14\baselineskip}
\begin{theorem}[Compactness from energy and supercritical integrability]
\label{thm:energy-compactness}
Let $3\le n\le9$, let $\Omega\subset\mathbb R^n$ be any bounded
$C^3$ domain, and retain the reaction hypotheses
\eqref{i:eq:H}--\eqref{i:eq:super} and the compact family $\mathcal K$.
Fix $A_0<\infty$. All solutions
$u\in C^2(\Omega)\cap C^1(\overline\Omega)$ of \eqref{i:eq:PDE}
with $\ind(u,\Omega)\le k$ and
\begin{equation}\label{eq:uniform-inputs}
 \int_\Omega\bigl(|Du|^2+|u|^q\bigr)\,\mathrm{d}x\le A_0
\end{equation}
satisfy $\|u\|_{L^\infty(\Omega)}\le C$, where $C$ depends only on
the prescribed data, $\Omega$, and $A_0$. They form a relatively
compact set in $C^2(\overline\Omega)$.
If $\lambda\ge\lambda_0>0$, the Dirichlet-energy bound
$\int_\Omega|Du|^2\le A_0$ alone suffices, with constants also
depending on $\lambda_0$.
\end{theorem}

Theorem~\ref{thm:energy-compactness} applies once these two integral
bounds are available. On star-shaped domains, they follow from
Theorem~\ref{i:thm:energy}. All subsequent compactness arguments
hold on any bounded $C^3$ domain.

\begin{corollary}[Uniform regularity and compactness]\label{cor:full-compactness}
For every $0<\alpha<1$, the admissible solutions satisfy
\[
 \|u\|_{C^{2,\alpha}(\overline\Omega)}\le C_\alpha,
\]
and they form a relatively compact set in $C^2(\overline\Omega)$. If
$\lambda_j\to\lambda$ and $f_j\to f$ in $C^1_{\rm loc}$ along a
convergent subsequence, its limit solves the corresponding Dirichlet
problem and has Morse index at most $k$.
The same conclusions hold for the family in
Theorem~\ref{thm:energy-compactness}, with constants also depending
on $A_0$.
\end{corollary}

The boundary part of the proof rests on an estimate for stable
solutions that does not use convexity of the reaction and may be of
independent interest. It holds on every bounded $C^3$ domain, with no supercritical
condition. We write $\delta(x)=\dist(x,\partial\Omega)$ and
$E_a(r)=\int_{\Omega\cap B_r(a)}|Du|^2$.

\Needspace{17\baselineskip}
\begin{theorem}[Boundary decay for stable solutions]\label{thm:boundary-intro}
Let $3\le n\le9$, and let $\Omega\subset\R^n$ be a bounded domain of
class $C^3$. There are $\gamma\in(0,1)$, $C$, and $R_*>0$, depending
only on $n$ and $\Omega$, with the following property. Let
$f\in C^1(\R)$ be nondecreasing with $f\ge-M$, $M\ge0$, put $K=0$ if $f\ge0$ and
$K=M+f(0)^+$ otherwise, and let $u\in C^2(\Omega)\cap
C^1(\overline\Omega)$ solve $-\Delta u=f(u)$ in $\Omega$ and $u=0$ on
$\partial\Omega$. If $u$ is stable in $\Omega\cap B_{2R}(a)$ for some
$a\in\partial\Omega$ and $0<R\le R_*$, then, with
$\Theta^2=R^{2-n}E_a(2R)+K^2R^2$,
\begin{equation}\label{eq:boundary-intro}
 r^{2-n}E_a(r)\le C\Bigl(\frac rR\Bigr)^{2\gamma}\Theta^2
 \quad(0<r\le R),
 \qquad
 |u(x)|\le C\Bigl(\frac{\delta(x)}R\Bigr)^{\gamma}\Theta
 \quad(x\in\Omega\cap B_{R/4}(a)).
\end{equation}
\end{theorem}

For nonnegative, nondecreasing, convex reactions, estimates of this kind
are the boundary part of \cite[Theorem 1.5]{CFRS}; Erneta
\cite{Erneta} and Cabr\'e \cite{CabreRadial} also assume convexity. In
\cite{CFRS} convexity enters through a closedness theorem for stable
solutions \cite[Theorem 4.1]{CFRS}, which is used to pass to the limit
in a blow-up sequence whose reactions need not converge. We replace it
by two facts. The primitives of nondecreasing reactions are convex and
converge strongly after normalization (Lemma~\ref{c:lem:primitive}),
even when the reactions themselves do not. The dilation derivative
$x\cdot DU$ satisfies a Jacobi equation which, together with stability,
forces a radially constant limit to be harmonic
(Lemma~\ref{c:lem:dilation}).

To deduce Theorem~\ref{thm:stable-signed}, we first control the
global energy by $\|u\|_{L^1}+K$. A Rellich identity bounds the
positive Green flux by the energy and the signed error. The Whitney
estimate then makes the energy in a layer of width $t$ at most a
fixed multiple of $t$ times this bound. Absorbing a sufficiently thin
layer leaves only interior energy, which is controlled by the stable
interior estimate. This also explains why the global signed estimate
needs no convexity of the domain. When $f\ge0$, the energy estimate
already follows from \cite[Proposition 5.5]{CFRS}, whose hypotheses
do not include convexity of the reaction.

When $f\ge0$, the maximum principle gives $u\ge0$, and in \cite{FZ} the
moving plane method, which needs this positivity, confines the maximum
of $u$ to a fixed compact subset of $\Omega$; the problem then becomes
an interior one. Under \eqref{i:eq:H} the torsion comparison of
Theorem~\ref{i:thm:energy} still bounds the negative part of every
solution, but Example~\ref{ex:negative-solution} below is an admissible
solution that is negative everywhere in the domain. There is therefore
no nonnegative boundary collar guaranteed for every admissible solution,
so the positivity argument of \cite{FZ} does not apply to this class.
We work instead at the physical
boundary, by blow-up. The difficulty is compactness of stable
normalizations near the boundary: their reactions need not converge in
$C^1$, and the limiting arguments of the stable boundary theory, which
use convexity of the reaction, are not available.

The hypotheses allow nonconvex reactions that take negative values,
as the following example shows.
\begin{example}[A nonconvex family]\label{ex:nonconvex}
Choose $0<a_1<1$ and $\chi\in C_c^\infty((1,2))$ equal to
one near $t_*=3/2$. For a large frequency $N$, put
$\psi_N(t)=N^{-1}\chi(t)\sin(Nt)$ and
\[
 f_a(t)=e^t-a+\varepsilon\psi_N(t),\qquad a\in[0,a_1].
\]
The norms $\|\psi_N'\|_\infty$ remain bounded as $N\to\infty$.
Choose $\varepsilon>0$ so small that
$\varepsilon\|\psi_N'\|_\infty\le e/2$ for all large $N$.
Then $f_a'>0$, $f_a(0)=1-a\ge1-a_1$, and the family is bounded below.
Choose $N$ with $\sin(Nt_*)=1$ and $\varepsilon N>e^{t_*}$. Then
$f_a''(t_*)=e^{t_*}-\varepsilon N<0$. The family is compact in
$C^1_{\rm loc}$. For $a>0$, one has $f_a(t)\to-a<0$ as
$t\to-\infty$. For each
fixed $q>2^*$ the exponential term gives $tf_a(t)\ge q\int_0^t f_a$
for all sufficiently large $t$, uniformly in $a$. Thus
\eqref{i:eq:H}--\eqref{i:eq:super} hold with suitable uniform
constants.
When $a=0$, the reaction is positive, nondecreasing, nonconvex, and
superlinear. It therefore also gives an explicit class covered by
Theorem~\ref{thm:stable-signed} with $K=0$ and by
Corollary~\ref{cor:extremal-nonconvex}.
\end{example}

\Needspace{28\baselineskip}
\begin{example}[A negative Dirichlet solution]\label{ex:negative-solution}
In $B_1\subset\R^3$, set
\[
 u(x)=-|x|^4+\frac83|x|^2-\frac53
      =-(1-|x|^2)\left(\frac53-|x|^2\right).
\]
Then $u<0$ in $B_1$ and $u=0$ on $\partial B_1$. Define
\[
 f(t)=
 \begin{cases}
 -17+\exp\!\left(\frac{15}{2}(t+\frac53)\right),&t\le-\frac53,\\[2pt]
 \frac{32}{3}-20\sqrt{\frac19-t},&-\frac53\le t\le0,\\[2pt]
 3+e^{30t},&t\ge0.
 \end{cases}
\]
At $-5/3$ the values and first derivatives of the adjacent pieces are
$-16$ and $15/2$; at zero they are $4$ and $30$. Thus $f\in C^1(\R)$,
$f'>0$, $f\ge-17$, and $f(0)=4$. The positive tail is exponential, so
for each fixed $q>6$ the primitive inequality holds for all
sufficiently large $t$, and the singleton $\{f\}$ is compact in
$C^1_{\rm loc}$. For $0\le r\le1$ one has
$\sqrt{1/9-u(r)}=4/3-r^2$, whence
\[
 f(u(r))=20r^2-16=-\Delta u(r),\qquad
 f'(u(r))=\frac{30}{4-3r^2}\in[15/2,30].
\]
The linearized potential is bounded, so the Morse index is finite, and
$u$ is an admissible solution with $\lambda=1$ for every $\Lambda\ge1$
and every index bound $k$ at least its index. We do not address the
existence of nodal solutions.
\end{example}

\begin{remark}[Boundary regularity]\label{rem:boundary-scope}
The $C^3$ hypothesis is used to control the second derivatives of a
tangential dilation field in the boundary energy argument, as in
\cite[Lemma 6.2]{CFRS}. For nonnegative, nondecreasing, convex
reactions, Erneta \cite{Erneta} obtains boundary H\"older regularity of
stable solutions on $C^{1,1}$ domains, including variable-coefficient
operators. Our argument does not reach $C^{1,1}$ domains.
\end{remark}

We recall the stable theory on which the interior part rests. For
nonnegative reactions, Cabr\'e, Figalli, Ros-Oton, and Serra
\cite{CFRS} proved interior H\"older estimates for stable solutions in
the optimal range $n\le9$, and global estimates on $C^3$ domains when
the reaction is also nondecreasing and convex. For reactions of
arbitrary sign, Peng, Zhang, and Zhou \cite{PZZ} proved interior
H\"older estimates for $2\le n\le5$. Through dimension nine, Cabr\'e
\cite[Remark 1.2 and Section 7]{Cabre} treats reactions with $f\ge-K$, and Peng
\cite{Peng} allows $f(t)\ge A\min\{0,t\}-K$ with $A,K\ge0$. Huang,
Zhou, and Zou \cite{HZZ} recently obtained interior H\"older estimates
for $2\le n\le9$ for all locally Lipschitz reactions, with right-hand
sides involving the gradient energy, or annular $L^1$ data of $u$ and
$f^-(u)$. At the boundary, the known estimates for stable solutions,
those of \cite{CFRS}, of Erneta \cite{Erneta}, and the quantitative
proof of Cabr\'e \cite{CabreRadial}, assume that the reaction is
nonnegative, nondecreasing, and convex. Cabr\'e records in
\cite[Subsection 1.6, item 1.3.2]{Cabre} that both proofs need these
three conditions and that it is not known whether they can be relaxed.
Theorem~\ref{thm:stable-signed} keeps monotonicity and removes the
other two, for $C^1$ reactions on $C^3$ domains.

For unrestricted smooth reactions, Villegas \cite{Villegas} shows
that an interior $L^q$ estimate in terms of an $L^p$ norm, with
$p<q$, cannot hold uniformly, even for stable solutions. This is a
different obstruction from finite-index blow-up: estimates for signed
reactions must retain additional information. In
Theorem~\ref{thm:stable-signed} this information is the lower bound and
the value $f(0)^+$; we do not claim that this dependence is optimal.

Bounded index alone does not give interior estimates of this kind. Let
$3\le n\le9$, $p=(n+2)/(n-2)$, and consider the bubbles
\[
 W_\varepsilon(x)=[n(n-2)]^{(n-2)/4}
 \left(\frac{\varepsilon}{\varepsilon^2+|x|^2}\right)^{(n-2)/2},
 \qquad \varepsilon>0.
\]
They solve $-\Delta W_\varepsilon=W_\varepsilon^p$ in $\R^n$, have
Morse index at most one on $B_1$, and satisfy
\[
 \sup_{\varepsilon>0}\int_{B_1}|DW_\varepsilon|^2<\infty,
 \qquad \|W_\varepsilon\|_{L^1(B_1)}\longrightarrow0,
 \qquad W_\varepsilon(0)\longrightarrow\infty
 \quad(\varepsilon\downarrow0).
\]
The reaction $(t_+)^p$ is $C^1$ and nonnegative, so neither form of
the interior H\"older estimate survives when stability is replaced by
an index bound, even an index bound of one. This is the critical
obstruction recalled in \cite[Section 1.1]{FZ}, and it is why the
strict inequality $q>2^*$ in \eqref{i:eq:super} is used in each of the
finite-index blow-up arguments below.

Two further results may be of independent interest.
Theorem~\ref{i:thm:hole} gives power decay of the Dirichlet energy on
all balls centered in $\overline\Omega$, uniformly over solutions and
with no assumption on the Morse index. Theorem~\ref{i:thm:puncture-proved}
shows that a solution in $H^1(B_2)\cap C^2(B_2\setminus\{0\})$ that is
stable in the punctured ball and whose reaction is bounded below extends
continuously through the puncture, with no monotonicity or convexity of
the reaction.

The stable estimates are proved first in
Sections~\ref{sec:stable-inputs}--\ref{sec:boundary-decay}.
The energy bound of Proposition~\ref{prop:stable-global-energy}
does not use the boundary H\"older estimate. Strong compactness of
stable normalizations, primitive compactness, and the Jacobi source
estimate then give the boundary decay needed for
Theorem~\ref{thm:stable-signed}.

The proof of Theorem~\ref{thm:global} first supplies the integral
input for Theorem~\ref{thm:energy-compactness}. The global
Pohozaev identity and the supercritical inequality give energy and
$L^q$ bounds, and a localized Pohozaev identity gives a power modulus
for the energy (Section~\ref{sec:energy-bounds}). Stable interior
estimates, removal of isolated interior points, and a finite-index
propagation lemma give uniform bounds on compact subsets
(Section~\ref{sec:interior-theory}). At the boundary, a positive Green
lift compares averages on Whitney balls with local boundary fluxes, and
stability converts these averages into energy bounds. Since finite index
leaves only finitely many unstable cells, the sequence converges
strongly in $H^1_0(\Omega)$ (Sections~\ref{sec:stable-inputs}
and~\ref{sec:boundary-flux}). Under a
sublinear normalization the reactions tend to zero in $C^1_{\rm loc}$,
and a localized Pohozaev comparison excludes energy atoms; this gives a
boundary propagation lemma (Section~\ref{sec:sublinear-boundary}). To
start it we need a Morrey bound for the weak limit at every boundary
point. Here the normalizations have arbitrary amplitude, and the
argument of Sections~\ref{sec:stable-normalizations}
and~\ref{sec:boundary-decay} described above applies. The stable
estimates are always applied strictly inside the domain, and no
approximation theorem for weak solutions is used.

\textit{Notation.}
Constants may depend on the fixed data unless otherwise specified.
We let
$-\Delta\tau=1$ in $\Omega$, $\tau=0$ on $\partial\Omega$.
Set $\mathsf D=\Lambda M\|\tau\|_\infty$.
Functions with zero physical boundary trace are extended by zero
when an $H^1$ norm is taken on a full ball. The notation $B_r^+$
means $B_r\cap\{x_n>0\}$. We write $\nabla u$ and $Du$
interchangeably for the gradient.

\section{Stable interior estimates and boundary flux}\label{sec:stable-inputs}
Throughout Sections~\ref{sec:stable-inputs}--\ref{sec:boundary-decay}, the domain may be any bounded $C^3$ domain. No supercritical assumption is used for the globally stable estimates.
\subsection{Classical estimates on stable balls}
All interior regularity below comes from one scaled estimate for stable
solutions whose reaction is bounded below.

\begin{proposition}[Stable balls]\label{i:prop:HZZ}
Let $2\le n\le9$. There are dimensional constants $\alpha_n\in(0,1)$,
$p_n>2$, and $C_n$ with the following property. Let $h\in C^1(\R)$
satisfy $h\ge-m$ for some $m\ge0$, and let $v\in C^2(B_r(x))$ be a
stable solution of $-\Delta v=h(v)$ in $B_r(x)$. Then
\begin{equation}\label{i:eq:HZZscaled}
 \|v\|_{L^\infty(B_{r/2}(x))}+r^{\alpha_n}[v]_{C^{\alpha_n}(B_{r/2}(x))}
 +r^{1-n/p_n}\|Dv\|_{L^{p_n}(B_{r/2}(x))}
 \le C_n\left(r^{-n}\int_{B_r(x)}|v|\,dy+mr^2\right).
\end{equation}
\end{proposition}
\begin{proof}
For $r=1$ and $x=0$, the H\"older bound is \cite[Theorem 1.2,
(1.19)]{HZZ} and the gradient bound is \cite[Theorem 1.1]{HZZ} with
$q=\infty$; both are stated for $C^2$ solutions and locally Lipschitz
reactions of any sign, and their right-hand sides involve $\|v\|_{L^1}$
and the $L^1$ and $L^\infty$ norms of $h^-(v)\le m$. For reactions
bounded below, the same two bounds, with right-hand side
$C_n(\|v\|_{L^1(B_1)}+m)$, are stated by Cabr\'e
\cite[Remark 1.2 and Section 7]{Cabre} for smooth stable solutions. The general case
follows by applying the estimate to $V(z)=v(x+rz)$, which solves
$-\Delta V=r^2h(V)$ with $r^2h\ge-mr^2$, and scaling back.
\end{proof}

Only the existence of some positive H\"older exponent and some
integrability exponent $p_n>2$ is used below.

\subsection{Averaged Green control by the boundary flux}\label{w:sec:green}
We first compare the average of a positive Green potential on a
Whitney ball with its boundary flux. Denote by $G_\Omega$ the positive
Dirichlet Green function and by
$P_\Omega(s,y)=-\partial_{\nu_s}G_\Omega(s,y)$ its Poisson kernel.

We use the classical estimates, with $\delta(x)=\dist(x,\partial\Omega)$,
\begin{align}
 0\le G_\Omega(x,y)&\le C\min\{|x-y|^{2-n},
                 \delta(x)\delta(y)|x-y|^{-n}\},\label{w:green-bound}\\
 P_\Omega(s,y)&\asymp \delta(y)|s-y|^{-n}.
 \label{w:poisson-bound}
\end{align}
These hold on bounded $C^2$ domains, in particular on the fixed domain here; see \cite{GW,Krantz}.
The constants below are invariant under translation, rotation, and
dilation of this fixed domain.

\begin{lemma}[A potential average and a source mass]\label{w:lem:green}
Let $-\Delta v=g\ge0$ in $\Omega$, $v=0$ on $\partial\Omega$,
and put $p=-\partial_\nu v\ge0$. Let $x\in\Omega$ have small
distance $h=\delta(x)$, and let $a$ be its nearest boundary point.
For $B=B_{h/4}(x)$ and a fixed sufficiently large $L$, set
$\Delta_h(a)=\partial\Omega\cap B_{Lh}(a)$. Then
\begin{align}
 \fint_B v\dd&\le Ch\fint_{\Delta_h(a)}p\dS,
 \label{w:avg-green}\\
 \int_{B_{h/2}(x)}g\dd&\le C\int_{\Delta_h(a)}p\dS.
 \label{w:source-green}
\end{align}
The same statements hold for balls whose radii are fixed smaller
fractions of their boundary distance, with changed constants.
\end{lemma}
\begin{proof}
Write $\omega^y(\Delta)=\int_\Delta P_\Omega(s,y)\dS(s)$.
We first prove the kernel inequality
\begin{equation}\label{w:kernel-avg}
 \fint_B G_\Omega(z,y)\,\mathrm{d}z
 \le Ch^{2-n}\omega^y(\Delta_h(a)),\qquad y\in\Omega.
\end{equation}
If $|y-a|\le4h$, then $\delta(y)\le4h$ and
$\omega^y(\Delta_h(a))\ge c>0$. For completeness, integrate
\eqref{w:poisson-bound} on a boundary ball of radius $\delta(y)$
centered at a nearest boundary point to $y$; that ball lies in
$\Delta_h(a)$ if $L$ is fixed large enough. The Newton kernel
bound gives $\fint_B G_\Omega(z,y)\,\mathrm{d}z\le Ch^{2-n}$.
This proves \eqref{w:kernel-avg} in the near case.
If $|y-a|>4h$, all $z\in B$ satisfy $|z-y|\asymp|a-y|$.
The second Green bound and the Poisson lower bound give
\[
 \fint_B G_\Omega(z,y)\,\mathrm{d}z
 \le C\frac{h\delta(y)}{|a-y|^n},\qquad
 \omega^y(\Delta_h(a))\ge
 c\frac{h^{n-1}\delta(y)}{|a-y|^n}.
\]
For $4h<|y-a|\le2Lh$, the same lower bound follows by
integrating over a fixed boundary subball of radius comparable to $h$;
for $|y-a|>2Lh$, distances are directly comparable.
This proves \eqref{w:kernel-avg}.
Integrate it against $g(y)\,\mathrm{d}y$ and use Tonelli together with
$p(s)=\int_\Omega P_\Omega(s,y)g(y)\,\mathrm{d}y$.
Since $|\Delta_h(a)|\asymp h^{n-1}$, this gives \eqref{w:avg-green}.
For $y\in B_{h/2}(x)$, the harmonic measure lower bound is $c>0$;
integrating the flux formula on $\Delta_h(a)$ gives
\eqref{w:source-green}.
\end{proof}

\begin{lemma}[Weighted and unweighted $L^1$ norms]
\label{lem:green-weighted-L1}
Let $\varphi_1>0$ be the first Dirichlet eigenfunction, normalized
by $\int_\Omega\varphi_1=1$, and let $v=G_\Omega[g]$ with
$g\in L^1(\Omega)$, $g\ge0$. Then
\begin{equation}\label{eq:green-weighted-L1}
 c_\Omega\int_\Omega v\varphi_1
 \le\int_\Omega v
 \le C_\Omega\int_\Omega v\varphi_1 .
\end{equation}
\end{lemma}
\begin{proof}
The torsion function and $\varphi_1$ are positive in $\Omega$,
vanish on its boundary, and have strictly negative continuous
outward normal derivatives. The Hopf lemma and compactness of the
boundary therefore give $c\varphi_1\le\tau\le C\varphi_1$ on
$\overline\Omega$.
Symmetry of the Green kernel and Tonelli's theorem give
\[
 \int_\Omega v=\int_\Omega\tau g,\qquad
 \int_\Omega v\varphi_1
       =\lambda_1(\Omega)^{-1}\int_\Omega\varphi_1 g.
\]
Combining these identities with the comparison of $\tau$ and
$\varphi_1$ proves the claim. The same identities show that all
the displayed integrals are finite.
\end{proof}

\subsection{Stable Whitney cells and the finite index count}\label{w:sec:whitney}
The next estimate uses stability only on interior balls. It is the
mechanism that avoids assuming signed stable boundary regularity.
Choose the maximal dyadic cubes $Q\subset\Omega$ satisfying
$\dist(Q,\partial\Omega)\ge64\sqrt n\,\ell_Q$.
They have disjoint interiors and form a Whitney decomposition
$\mathcal W$. If $x_Q$ is the center and
$d_Q=\dist(x_Q,\partial\Omega)$, maximality applied to the dyadic
parent gives
\[
 64\sqrt n\,\ell_Q\le d_Q\le130\sqrt n\,\ell_Q.
\]
Put $B_Q=B_{8\sqrt n\,\ell_Q}(x_Q)$. This ball contains $4Q$,
and the radius of $2B_Q$ is at most $d_Q/4$, so
$2B_Q\Subset\Omega$. If $2B_Q$ and $2B_P$ intersect, the
Lipschitz property of distance yields
\[
 |d_Q-d_P|\le|x_Q-x_P|
 \le\tfrac14(d_Q+d_P),\qquad
 \frac35\le\frac{d_Q}{d_P}\le\frac53.
\]
Thus their side lengths are comparable. All neighboring cubes
then have volume comparable to $\ell_Q^n$ and lie in a fixed
dimensional enlargement of $Q$. Their disjoint interiors bound
the degree of the intersection graph of $\{2B_Q\}$ by a
dimensional constant. Denote a corresponding coloring number
by $N_n$. Within each color class even the balls $2B_Q$ are
pairwise disjoint.

More generally, in the same geometry suppose
\begin{equation}\label{w:general-lift}
 -\Delta U=h(U),\quad h\ge-m,\quad
 V=U+Z\ge0,\quad -\Delta V=G\ge0,\quad
 V|_{\partial\Omega}=U|_{\partial\Omega}=0,
\end{equation}
where $G=h(U)+m$, $0\le Z\le b\delta$, and
$p=-\partial_\nu V\ge0$. In applications $Z$ is the scaled torsion
correction. A Whitney cube is called good if $U$ is stable on the
ball $B_Q$; all other cubes are bad. Let $a_Q$ be a nearest
boundary point to $x_Q$ and fix
$\Delta_Q=\partial\Omega\cap B_{Ld_Q}(a_Q)$, with $L$ sufficiently
large and fixed. Lemma~\ref{w:lem:green}, with changed fixed
fractions of the boundary distance, then controls the averages
and source masses on the balls used below by this same patch.

\begin{lemma}[Energy on a good cell]\label{w:lem:cell}
For every good Whitney cell with $\ell_Q$ bounded above,
\begin{equation}\label{w:cell}
 \int_Q|DU|^2\dd
 \le C\ell_Q^n
 \left(\fint_{\Delta_Q}p\dS+b+m\ell_Q\right)^2,
\end{equation}
where $|\Delta_Q|\asymp\ell_Q^{n-1}$.
\end{lemma}
\begin{proof}
Proposition~\ref{i:prop:HZZ},
Lemma~\ref{w:lem:green}, and $|U|\le V+Z$ give
\begin{equation}\label{w:cell-sup}
 S_Q:=\|U\|_{L^\infty(2Q)}
 \le C\ell_Q\left(\fint_{\Delta_Q}p\dS+b+m\ell_Q\right).
\end{equation}
Also, since $|h(U)|\le G+m$, the harmonic measure estimate gives
\begin{equation}\label{w:cell-source}
 \int_{2Q}|h(U)|\dd
 \le C\ell_Q^{n-1}\fint_{\Delta_Q}p\dS+Cm\ell_Q^n.
\end{equation}
Test the equation by $U\eta^2$, where $\eta=1$ on $Q$,
$\eta$ is supported in $2Q$, and $|D\eta|\le C/\ell_Q$.
Young's inequality yields
\[
 \int_Q|DU|^2\dd
 \le 2S_Q\int_{2Q}|h(U)|\dd
       +C\ell_Q^{n-2}S_Q^2.
\]
Insert \eqref{w:cell-sup} and \eqref{w:cell-source} to obtain \eqref{w:cell}.
\end{proof}

\begin{lemma}[Only finitely many bad cells]\label{w:lem:bad}
If $\ind(U,\Omega)\le k$, at most $N_nk$ Whitney cells are bad.
\end{lemma}
\begin{proof}
In each color class the corresponding balls are pairwise disjoint.
If $k+1$ of those balls were unstable, choose one compactly supported
negative direction in each. Disjointness makes their span a negative
subspace of dimension $k+1$. Thus each color class contains at most
$k$ bad cells. The same argument applies first to finite collections
and therefore also bounds the total count in an infinite decomposition.
\end{proof}

\begin{proposition}[Energy in a thin boundary layer]\label{w:prop:strip}
In a fixed boundary coordinate neighborhood $B_R$, suppose the
flux $p$ is bounded in $L^2(\partial\Omega\cap B_{2R})$ and
$b,m\ge0$. For all sufficiently small $t$, the union
$\mathcal G_t$ of good cells meeting
$B_R\cap\{\delta<t\}$ satisfies
\begin{equation}\label{w:strip}
 \int_{\mathcal G_t}|DU|^2\dd
 \le C_R t\left(\int_{\partial\Omega\cap B_{2R}}p^2\dS+b^2+m^2\right).
\end{equation}
Use a slightly smaller $B_R$ if necessary to keep all patches in
$B_{2R}$. The constant is independent of $b,m$ and the flux, and is
uniform under boundary dilations of the fixed domain.
\end{proposition}
\begin{proof}
A cell meeting this layer has $\ell_Q\le Ct$. At each dyadic
size $s$, its associated boundary patches have bounded overlap.
Indeed, if a boundary point $z$ belongs to $\Delta_Q$ and
$\ell_Q\asymp s$, then the patch construction and $d_Q\asymp s$
give $|x_Q-z|\le Cs$. The corresponding disjoint cubes have
volume comparable to $s^n$ and lie in $B_{C's}(z)$, so there
are only boundedly many of them. This packing argument and the
preceding graph estimate are unchanged by translation, rotation,
or dilation of the domain. Jensen's inequality
and \eqref{w:cell} imply
\[
 \sum_{\ell_Q\asymp s}\int_Q|DU|^2\dd
 \le C_R s\left(\int_{\partial\Omega\cap B_{2R}}p^2\dS+b^2+m^2\right).
\]
Sum $s\le Ct$ over dyadic sizes, using $\sum_{s\le Ct}s\le C t$.
\end{proof}

\subsection{A global energy bound for stable signed solutions}
\label{w:sec:stable-global-energy}
We isolate a consequence of the layer estimate that does not use
supercriticality or convexity of the domain.

\begin{proposition}[Energy controlled by the $L^1$ norm]
\label{prop:stable-global-energy}
Under the hypotheses of Theorem~\ref{thm:stable-signed},
\begin{equation}\label{eq:stable-energy-L1}
 \|Du\|_{L^2(\Omega)}
 \le C_{n,\Omega}\bigl(\|u\|_{L^1(\Omega)}+K\bigr).
\end{equation}
\end{proposition}
\begin{proof}
The assumptions on $u$ make it bounded for each individual solution.
Since $f(u)$ is bounded, the zero Dirichlet problem and uniqueness for
bounded harmonic functions give $u\in W^{2,p}(\Omega)$ for every finite
$p$. Thus all the following energy and Rellich identities are valid.
Write $E=\int_\Omega|Du|^2$ and $L=\int_\Omega|u|$.
If $f\ge0$, replace $M$ by zero, so $M=K=0$ and $u\ge0$.
Otherwise $M\le K$. Monotonicity gives, for every attained value $t$,
\begin{equation}\label{eq:primitive-signed-global}
 tf(t)\ge-K|t|,\qquad
 |F(t)|\le tf(t)+2K|t|,\qquad F(t)=\int_0^t f(s)\,\mathrm{d}s.
\end{equation}
For $t\ge0$, this follows from $-Mt\le F(t)\le tf(t)$.
For $t<0$, the values of $f$ on $[t,0]$ lie in
$[-M,f(0)^+]$, so $|tf(t)|,|F(t)|\le K|t|$.
In the nonnegative case only $t\ge0$ is attained and
$0\le F(t)\le tf(t)$. Testing by $u$ therefore yields
\[
 \int_\Omega|F(u)|\le E+2KL.
\]

Choose a smooth vector field $X$ on $\overline\Omega$ with
$X\cdot\nu\ge1$ on $\partial\Omega$; a finite boundary cover gives
such a field with bounded first derivatives. The Rellich identity,
without any star-shapedness assumption, gives
\begin{align*}
 \frac12\int_{\partial\Omega}(X\cdot\nu)(\partial_\nu u)^2\,\mathrm{d}S
 &=\int_\Omega\left[Du\cdot DX\,Du
       -\frac12(\operatorname{div}X)|Du|^2
       +F(u)\operatorname{div}X\right]\,\mathrm{d}x\\
 &\le C_\Omega(E+KL).
\end{align*}
Let $V=u+M\tau\ge0$ and $p=-\partial_\nu V\ge0$.
The torsion correction has $0\le M\tau\le C_\Omega M\delta$
and bounded normal derivative. Hence
\begin{equation}\label{eq:stable-flux-global}
 \int_{\partial\Omega}p^2\,\mathrm{d}S
 \le C_\Omega(E+KL+M^2).
\end{equation}

All Whitney cells are now good, since $u$ is stable in the entire
domain. Apply Proposition~\ref{w:prop:strip} with
$b=C_\Omega M$ and $m=M$, and sum over a fixed finite boundary cover.
For $0<t<t_\Omega$ this gives
\begin{equation}\label{eq:stable-layer-absorb}
 \int_{\{\delta<t\}}|Du|^2
 \le C_{n,\Omega}t(E+KL+M^2).
\end{equation}
Fix $t>0$, depending only on $n,\Omega$, such that the coefficient
of $E$ on the right is at most $1/2$.
The compact set $\{\delta\ge t\}$ is covered by finitely many balls
whose doubled balls lie in $\Omega$. The gradient part of
Proposition~\ref{i:prop:HZZ}, followed by H\"older's inequality, bounds
the energy there by $C_{n,\Omega,t}(L+M)^2$. Combining this bound with
\eqref{eq:stable-layer-absorb} and using $M\le K$ and
$KL\le(L+K)^2/4$, we obtain
\[
 E\le\tfrac12E+C_{n,\Omega}(L+K)^2.
\]
Absorption proves \eqref{eq:stable-energy-L1}.
\end{proof}

For $f\ge0$, \eqref{eq:stable-energy-L1} also follows by covering from
\cite[Proposition 5.5]{CFRS}. The argument above proves the signed
version using the same positive Green lift as the local compactness
argument. In particular, it does not use
Theorem~\ref{thm:boundary-intro}, so no boundary regularity estimate
has entered the proof of this energy bound.

\section{Stable normalizations and annular rigidity}\label{sec:stable-normalizations}
\subsection{Normalized data and local compactness}\label{c:sec:compact}
We allow arbitrary positive amplitudes. The normalized reaction need
not converge in $C^1$, so stable estimates are used before a limiting
equation is identified. The following definition records the precise
data needed at the physical boundary.

In this section and in Sections~\ref{c:sec:liouville}
and~\ref{c:sec:stable-boundary}, the fixed domain $\Omega$ may be any
bounded domain of class $C^3$; convexity of $\Omega$ is not used. Let
$D_j$ be boundary dilations and rotations of $\Omega$, with the origin
on the boundary and the inward normal equal to $e_n$. They tend locally
in $C^3$ to $\R^n_+$ as their physical scales tend to zero. Write
$\delta_j=\dist(\cdot,\partial D_j)$. For fixed $R$ and large $j$, the
complement of $D_j$ contains $B_R\cap\{x_n<-R/4\}$, so zero-set
Poincar\'e gives $\|U_j\|_{L^2(B_R)}\le C_nR\|DU_j\|_{L^2(B_R)}$ for
the zero extensions.
Thus the local energy bounds used below also control the full
$H^1$ norm required in Lemma~\ref{c:lem:compact}.

\Needspace{10\baselineskip}
\begin{definition}[Admissible normalized data]\label{def:normalized-data}
Fix $R>0$ and a constant $C_*\ge1$. The same $C_*$ is kept fixed
throughout this section and Section~\ref{sec:boundary-decay}.
A sequence is admissible on $B_R$ if the following hold.
\begin{enumerate}[label=(\roman*),leftmargin=*]
\item The functions $U_j\in C^2(D_j)\cap H^1_0(D_j)$ solve
\begin{equation}\label{c:normalized}
 -\Delta U_j=h_j(U_j),\qquad h_j\in C^1(\R),\qquad
 h_j'\ge0,\qquad h_j\ge-m_j,
 \qquad H_j(t)=\int_0^t h_j(s)\,\mathrm{d}s,
\end{equation}
and are stable in $D_j\cap B_R$. Their zero extensions belong to
$H^1(B_R)$.
\item There are nonnegative numbers $b_j,m_j,\eta_j\to0$ such
that, in $D_j\cap B_R$,
\begin{equation}\label{c:small-parameters}
 U_j\ge-b_j\delta_j,\qquad U_jh_j(U_j)\ge-\eta_j(1+|U_j|),
 \qquad |H_j(U_j)|\le C_*|U_jh_j(U_j)|+\eta_j(1+|U_j|).
\end{equation}
\item The functions have a global positive Green lift
\[
 V_j=U_j+Z_j=G_{D_j}[g_j],\qquad
 g_j=h_j(U_j)+m_j\in L^1(D_j),\quad g_j\ge0,
\]
where $Z_j\in H^1_0(D_j)\cap C^1(\overline D_j)$,
$0\le Z_j\le b_j\delta_j$, and
$|\partial_\nu Z_j|\le b_j$. Put
$p_j(s)=\int_{D_j}P_{D_j}(s,y)g_j(y)\,\mathrm{d}y$ and define
$\partial_\nu U_j=-p_j-\partial_\nu Z_j$.
\item One has $U_jh_j(U_j)\in L^1(D_j\cap B_R)$ and, for every
$\chi\in C_c^\infty(B_R)$, the energy test is valid:
\begin{equation}\label{eq:normalized-energy-test}
 \int\chi^2|DU_j|^2+2\int\chi U_jDU_j\cdot D\chi
      =\int\chi^2U_jh_j(U_j).
\end{equation}
For $X=\eta e$ supported in $B_R$, with $e$ constant,
$\eta\ge0$, and $e\cdot\nu_j>0$ on the physical boundary in its
support, the local Rellich inequality is also valid:
\begin{align}\label{eq:normalized-rellich}
 \frac12\int_{\partial D_j}(X\cdot\nu_j)(\partial_\nu U_j)^2\dS
 \le\int_{D_j}\bigl[DU_j\cdot DX\,DU_j
 -\tfrac12(\operatorname{div}X)|DU_j|^2
 +H_j(U_j)\operatorname{div}X\bigr]\dd.
\end{align}
\end{enumerate}
No uniform global energy bound on $D_j$ is part of the definition.
\end{definition}

The boundary trace in this definition agrees with the classical one
whenever the latter is regular. The Green lift supplies the constants
in the averaged kernel estimates uniformly under dilation. The local
energy and Rellich hypotheses are included explicitly so that the
definition also covers normalizations of the original weak limit.

\begin{lemma}[Availability under rescaling]\label{lem:normalized-availability}
Let $\Omega$ be a bounded domain of class $C^3$. For each $j$, let
$f_j\in C^1(\R)$ be nondecreasing with $f_j\ge-M_j$, define $K_j$ from
$f_j$ and $M_j$ as in Theorem~\ref{thm:boundary-intro}, and let $u_j$ be
a classical solution as in that theorem with reaction $f_j$.
Let $a_j\in\partial\Omega$, $r_j\to0$, $A_j>0$, and
$U_j(x)=A_j^{-1}u_j(a_j+r_jO_jx)$. If $u_j$ is stable in the cap being
rescaled and
\begin{equation}\label{c:sizes-general}
 b_j:=CM_jr_j/A_j\to0,\qquad m_j:=M_jr_j^2/A_j\to0,\qquad
 \eta_j:=K_jr_j^2/A_j\to0,
\end{equation}
with $C$ depending only on $\Omega$, then the $U_j$ are admissible
normalized data, with $C_*=1$, on every fixed ball $B_R$ for which
$D_j\cap B_R$ lies in the rescaled stability region for large $j$.
\end{lemma}
\begin{proof}
Drop the index $j$ from $f_j,M_j,K_j$ and put
$h_j(t)=r_j^2A_j^{-1}f(A_jt)$, so that $h_j\ge-m_j$ and
$H_j(t)=r_j^2A_j^{-2}F(A_jt)$. For $t\ge0$, monotonicity gives
$-m_jt\le H_j(t)\le th_j(t)$ and $th_j(t)\ge-m_jt$. If $f\ge0$, then
$u\ge0$, no negative values are attained, we may take $M=K=0$, and
\eqref{c:small-parameters} holds with $\eta_j=0$. Otherwise, for $t<0$
the values of $h_j$ on $[t,0]$ lie in $[-m_j,h_j(0)^+]$, so $|th_j(t)|$
and $|H_j(t)|$ are at most $r_j^2A_j^{-1}(M+f(0)^+)|t|=\eta_j|t|$. Since
$m_j\le\eta_j$, in both cases \eqref{c:small-parameters} holds with
$C_*=1$.

Since $f\ge-M$, the torsion comparison gives $u+M\tau\ge0$. Put
$Z_j(x)=A_j^{-1}M\tau(a_j+r_jO_jx)$. Then $0\le Z_j\le b_j\delta_j$ and
$|\partial_\nu Z_j|\le b_j$ for a constant depending only on
$\|D\tau\|_\infty$, so $U_j\ge-b_j\delta_j$, and
$V_j=U_j+Z_j$ is the Green potential of $h_j(U_j)+m_j\ge0$ because
$u$ is classical and $f(u)$ is bounded. The energy test and the
Rellich identity hold because $u\in W^{2,p}$ up to the boundary
for every $p<\infty$. Their pullbacks have exactly the forms
\eqref{eq:normalized-energy-test}--\eqref{eq:normalized-rellich}.
Stability and zero trace are preserved by rescaling.
\end{proof}

We will use the following local statement with a fixed gap between
its two radii. This avoids requiring energy control up to an
artificial spherical boundary when selecting approximants later.

\begin{lemma}[Strong stable compactness on nested caps]\label{c:lem:compact}
Let $0<r<R$. Suppose the normalized data are admissible on $B_R$,
and the zero extensions satisfy
\begin{equation}\label{eq:local-normalized-bound}
 \sup_j\int_{B_R}(|DU_j|^2+U_j^2)\dd<\infty.
\end{equation}
After extraction they converge strongly in $H^1(B_r)$ and locally
uniformly in $B_r^+$ to a continuous, nonnegative superharmonic
function $U$ with zero trace on the flat boundary. Constants in
the estimates used for this compactness may depend on $C_*$,
$n,\Omega,r,R$ and their gap, but not on a $C^1$ bound for $h_j$.
\end{lemma}
\begin{proof}
Choose $r<r_1<r_2<r_3<R$. By \eqref{c:small-parameters},
$|U_jh_j(U_j)|\le U_jh_j(U_j)+2\eta_j(1+|U_j|)$.
Take $\chi=1$ on $B_{r_3}$, supported in $B_R$, in the local energy
test. The primitive bound in \eqref{c:small-parameters} and Young's
inequality give
\begin{equation}\label{eq:potential-nested}
 \int_{D_j\cap B_{r_3}}|H_j(U_j)|\dd
 \le C_{r,R}\int_{B_R}(|DU_j|^2+U_j^2)\dd+C_{r,R}\eta_j.
\end{equation}
Here and below the intermediate radii are fixed functions of $r,R$.
In \eqref{eq:normalized-rellich}, take $e=-e_n$ and a nonnegative
cutoff equal to one on $B_{r_2}$ and supported in $B_{r_3}$.
For large $j$, $e\cdot\nu_j\ge1/2$ there. The energy bound and
\eqref{eq:potential-nested}, together with
$p_j=-\partial_\nu U_j-\partial_\nu Z_j$, imply
\begin{equation}\label{eq:flux-nested}
 \int_{\partial D_j\cap B_{r_2}}p_j^2\dS\le C_{r,R}.
\end{equation}

For a Whitney cell in $B_{r_1}$ sufficiently close to the physical
boundary, its enlarged stability ball and boundary patch lie in
the preceding caps. Lemma~\ref{w:lem:cell} and the stable supremum
estimate give
\begin{align}\label{c:cell-recalled}
 \|U_j\|_{L^\infty(2Q)}
 &\le C\ell_Q\left(\fint_{\Delta_Q}p_j\dS+b_j+m_j\ell_Q\right),\\
 \int_Q|DU_j|^2\dd
 &\le C\ell_Q^n\left(\fint_{\Delta_Q}p_j\dS+b_j+m_j\ell_Q\right)^2.
 \nonumber
\end{align}
All these cells are stable. Bounded patch overlap at a fixed size,
Jensen's inequality, and summation over $\ell_Q\le Ct$ show
\begin{equation}\label{eq:stable-layer-nested}
 \sup_j\int_{D_j\cap B_{r_1}\cap\{\delta_j<t\}}|DU_j|^2\dd
 \le C_{r,R}t
\end{equation}
for small $t$, after discarding finitely many indices if needed.

On compact interior sets Proposition~\ref{i:prop:HZZ} gives uniform bounds and H\"older estimates.
A subsequence converges locally uniformly. If $K$ is a fixed
interior compact set and $\zeta\ge0$ is a smooth cutoff equal to
one on a neighborhood of $K$, then
\[
 \int_K|h_j(U_j)|\dd
 \le\int\zeta h_j(U_j)\dd+2m_j\int\zeta\dd
 =\int DU_j\cdot D\zeta\dd+2m_j\int\zeta\dd\le C_K.
\]
For two indices, subtract the equations on a common interior
neighborhood and test by $(U_j-U_l)\eta^2$. Local uniform convergence,
this source mass bound, and Young's inequality yield
\[
 \int\eta^2|D(U_j-U_l)|^2\dd
 \le C\|U_j-U_l\|_\infty
       (\|h_j(U_j)\|_{L^1}+\|h_l(U_l)\|_{L^1})
       +C\|U_j-U_l\|_\infty^2\longrightarrow0.
\]
All norms on the right are on a fixed compact neighborhood of the
support of $\eta$. Thus the gradients converge strongly in the
interior without passing to a limiting reaction.

The graph of $\partial D_j$ tends locally to the flat boundary.
For each fixed $t>0$ and large $j$, the part of $B_r\cap D_j$
with $x_n<t$ lies in a physical layer of width $2t$, up to changing
the fixed constant. Estimate \eqref{eq:stable-layer-nested} controls
its energy by $C_{r,R}t$. Away from that layer we have strong
interior convergence. Letting first the indices tend to infinity
and then $t\downarrow0$ proves strong gradient convergence in
$B_r$. Rellich compactness supplies strong $L^2$ convergence there.
For every $t>0$ the zero extensions vanish on $B_r\cap\{x_n<-t\}$
when $j$ is large, so the limit has zero flat trace. Finally \eqref{c:small-parameters} gives
$U\ge0$, and $h_j\ge-m_j$ gives $-\Delta U\ge0$ in $B_r^+$.
\end{proof}

\subsection{Strong compactness of convex primitives}\label{c:sec:primitive}
The primitive $H_j$ is convex because $h_j$ is nondecreasing.
The following fact controls $H_j(U_j)$ even if $h_j$ has a steep
transition or no locally Lipschitz limiting reaction. Convexity of
$h_j$ is not required.

\begin{lemma}[Primitive compactness]\label{c:lem:primitive}
Let $G$ be a connected open set. Suppose $U_j\in C(G)$ and
$U_j\to U\ge0$ locally uniformly in $G$. Let
$h_j\in C^1(\R)$ be nondecreasing,
$h_j\ge-m_j$, $m_j\to0$, and $H_j(0)=0$, $H_j'=h_j$.
Assume that $h_j(U_j)$ is bounded in $L^1_{\rm loc}(G)$, that
$U_j^-$ tends locally uniformly to zero, and that the negative-value
contribution $H_j(U_j)\mathbf1_{\{U_j<0\}}$ tends to zero in
$L^1_{\rm loc}$. If $U\equiv0$, assume also
$|H_j(U_j)|\le C|U_jh_j(U_j)|+o(1)$ locally in $L^1$.
Then, after extraction, there is a single finite convex function $H$ on
$[0,\sup_G U)$, extended by its left limit at a finite endpoint,
such that
\begin{equation}\label{c:primitive-strong}
 H_j(U_j)\longrightarrow H(U)\quad\text{in }L^1_{\rm loc}(G).
\end{equation}
In the zero case take $H(U)=0$. In our application both extra
conditions follow from \eqref{c:small-parameters}. Let $K\Subset G$.
Where $U_j<0$ one has $|U_j|\le b_j\delta_j$, and
\eqref{c:small-parameters} gives
\[
 \int_K|H_j(U_j)|\mathbf1_{\{U_j<0\}}
 \le C_*\sup_KU_j^-\int_K|h_j(U_j)|+C\eta_j\longrightarrow0.
\]
When $U=0$, \eqref{c:small-parameters} is the required bound with
$C=C_*$, and local uniform convergence and the source mass bound give
$\|U_jh_j(U_j)\|_{L^1(K)}\to0$.
\end{lemma}
\begin{proof}
Replace $h_j,H_j$ by $h_j+m_j,H_j+m_jt$ during the proof, so the
derivatives are nonnegative. This changes their compositions by a
quantity tending locally uniformly to zero. Put $M=\sup_G U$.
If $0<t<M$, choose a compact ball on which $U>t+\eta$.
For large $j$, monotonicity and the local source mass bound give
$h_j(t)\le C_t$. Hence the convex primitives are equi-Lipschitz
on each compact subinterval of $[0,M)$. A diagonal subsequence
converges uniformly on these intervals to a convex nondecreasing $H$.

Fix $K\Subset G$. If $\sup_KU<M$, the conclusion is immediate,
apart from the already negligible negative-value contribution.
This also treats $M=\infty$. If $M<\infty$ and $K$ contains
points where $U=M$, fix $0<t<M$. For $U_j>t$,
\[
 0\le H_j(U_j)-H_j(t)\le(U_j-t)h_j(U_j).
\]
Since $\sup_KU_j\le M+o(1)$, it follows that
\begin{equation}\label{c:primitive-tail}
 \int_K\left|H_j(U_j)-H_j(\min\{\max\{U_j,0\},t\})\right|\dd
 \le C_K(M-t+o(1))+o(1).
\end{equation}
The truncated compositions converge uniformly to
$H(\min\{U,t\})$. Let $j\to\infty$ and then $t\uparrow M$.
Estimate \eqref{c:primitive-tail} proves that these truncated limits
are Cauchy in $L^1(K)$ and identifies their limit with the extended
$H(U)$. In particular a possibly infinite endpoint value occurs
only on a negligible set. If $M=0$, the additional bound in the
statement and the locally uniform convergence $U_j\to0$ prove
$H_j(U_j)\to0$ directly. This proves the lemma.
\end{proof}

\subsection{Dilation rigidity from the stability form}\label{c:sec:jacobi}
We first record a source estimate for one classical stable solution.
It holds in every dimension and uses the stability form itself,
rather than a bound for the Hessian of the solution.

\begin{lemma}[A Jacobi source estimate]\label{lem:jacobi-source}
Let $U$ be a classical stable solution of $-\Delta U=h(U)$ on an
open set $G\subset\mathbb R^n$, where $h\in C^1(\mathbb R)$ and
$h'\ge0$. Put $H(t)=\int_0^t h(s)\,\mathrm{d}s$ and $v=x\cdot DU$.
For $\phi,\eta\in C_c^\infty(G)$ with $\eta=1$ on a neighborhood
of $\operatorname{supp}\phi$, set
\[
 \mathcal J_\eta(U)
 =-2\int_G H(U)\operatorname{div}(x\eta^2)\,\mathrm{d}x
       +\int_G v^2|D\eta|^2\,\mathrm{d}x.
\]
Then $\mathcal J_\eta(U)\ge0$ and
\begin{equation}\label{eq:jacobi-source}
 4\left|\int_G h(U)\phi\,\mathrm{d}x\right|^2
 \le\mathcal J_\eta(U)\int_G|D\phi|^2\,\mathrm{d}x.
\end{equation}
\end{lemma}
\begin{proof}
Let $Q$ be the bilinear stability form. The differentiated equation is
$-\Delta v-h'(U)v=2h(U)$. Testing it with $v\eta^2$ and integrating
$h(U)x\cdot DU=x\cdot D(H(U))$ gives
\[
 Q(v\eta,v\eta)
 =2\int_G h(U)v\eta^2+\int_Gv^2|D\eta|^2
 =\mathcal J_\eta(U).
\]
These compactly supported tests are justified by local elliptic
regularity, or equivalently by difference quotients.
Since $\eta=1$ near $\operatorname{supp}\phi$,
$Q(v\eta,\phi)=2\int_Gh(U)\phi$. Cauchy--Schwarz for the
nonnegative form $Q$ and $h'\ge0$ give
\[
 |Q(v\eta,\phi)|^2
 \le Q(v\eta,v\eta)Q(\phi,\phi)
 \le\mathcal J_\eta(U)\int_G|D\phi|^2.
\]
This proves both assertions.
\end{proof}

For a sequence, primitive compactness makes this estimate useful
even when the reactions themselves have no limit. We need only the
following restricted rigidity statement.

\begin{lemma}[A radially constant stable limit is harmonic]
\label{c:lem:dilation}
In a half-annulus $G=\{a<|x|<b,\ x_n>0\}$, suppose the
solutions of \eqref{c:normalized} are stable and converge as in
Lemma~\ref{c:lem:compact}. Suppose additionally
$x\cdot DU_j\to0$ in local $L^2(G)$. Then $\Delta U=0$ in $G$.
If the limit has zero trace on the flat part, then $U=0$ in $G$.
\end{lemma}
\begin{proof}
The vanishing radial derivative makes $U$ independent of $|x|$.
Lemma~\ref{c:lem:primitive} applies; its two extra hypotheses follow
from \eqref{c:small-parameters}, as explained after its statement.
Consequently $H_j(U_j)\to H(U)$ locally in $L^1$, and $H(U)$
is also independent of $|x|$.

Given $\phi\in C_c^\infty(G)$, choose $\eta=1$ on a neighborhood
of its support. With $v_j=x\cdot DU_j$, primitive compactness and
local $L^2$ convergence of $v_j$ give
\[
 \mathcal J_\eta(U_j)
 =-2\int H_j(U_j)\operatorname{div}(x\eta^2)\dd
     +\int v_j^2|D\eta|^2\dd\longrightarrow0.
\]
Indeed $\int H(U)\operatorname{div}(x\eta^2)=0$, since $H(U)$ is
independent of the radial variable; this follows directly by polar
integration and needs no derivative of $H$. Lemma~\ref{lem:jacobi-source}
therefore gives $\int h_j(U_j)\phi\to0$. Thus the sources converge
distributionally to zero, and $U$ is harmonic. Write
$U(x)=W(x/|x|)$. Then $W\in H^1_0(S^{n-1}_+)$
is weakly harmonic on the hemisphere. Testing with $W$ gives
$W=0$. This proves the last assertion as well.
\end{proof}

\subsection{Annular rigidity for the limiting class}\label{c:sec:annular}
Let $L\in(0,\infty]$ and set $G=B_L^+$, with
$B_\infty^+=\R^n_+$. A full ball used below always lies strictly
inside the artificial radius $L$.

\begin{definition}[The class of normalized limits]\label{def:limit-class}
A function $U$ belongs to $\cC(G)$ if it is the limit of a sequence
of the data in Definition~\ref{def:normalized-data}, admissible on
every $B_R$ with $R<L$ for all sufficiently large indices, such that
their zero extensions converge strongly in $H^1(B_r)$ for every
$r<L$ and converge locally uniformly in $G$ to $U$. The underlying
domains are boundary dilations of the fixed domain. For $L=\infty$
all conditions are understood on each fixed ball. We write $\cC$
when the open set is understood.
\end{definition}
The functions in this class are continuous, nonnegative, and
superharmonic in $G$, with zero trace on its flat part, by
Lemma~\ref{c:lem:compact}. A classical equation for a limiting
$C^1$ reaction is not part of the definition.

\begin{lemma}[Rescaling and diagonal compactness]\label{lem:class-closure}
The classes $\cC(G)$ are closed under restriction to smaller
concentric half-balls and under the transformation
$U(x)\mapsto cU(sx)$, $c,s>0$, on $s^{-1}G$.
If $U_l\in\cC(G)$ and their zero extensions are bounded in
$H^1(B_R)$ for every $R<L$, a subsequence converges strongly in
$H^1(B_r)$ for every $r<L$, and locally uniformly in $G$, to a
member of $\cC(G)$. The approximants realizing this convergence
can be chosen from the admissible normalized data themselves.
\end{lemma}
\begin{proof}
Restriction preserves every local hypothesis. For a fixed
transformation put $\widetilde U_j(x)=cU_j(sx)$ and
$\widetilde Z_j(x)=cZ_j(sx)$ on $s^{-1}D_j$. Direct calculation gives
\begin{align}\label{eq:class-rescaling}
 \widetilde h_j(t)&=cs^2h_j(t/c),&
 \widetilde H_j(t)&=c^2s^2H_j(t/c),\\
 \widetilde b_j&=csb_j,&
 \widetilde m_j&=cs^2m_j,&
 \widetilde\eta_j&=cs^2\max\{c,1\}\eta_j.
 \nonumber
\end{align}
The boundary flux becomes $\widetilde p_j(x)=cs\,p_j(sx)$.
Stability, the energy tests, and the Rellich inequality transform
by change of variables, and the Green representation is preserved
by the scaling of the Dirichlet kernel. Thus the transformed
approximants are admissible and converge in the required norms.

For the second assertion choose radii $R_l\uparrow L$ and a compatible
compact exhaustion $K_l\Subset G\cap B_{R_l}$ of $G$. Choose one
approximant $W_l$ to $U_l$ on $B_{R_l}$, with error at most $1/l$
in the norm of zero extensions and within $1/l$ uniformly on $K_l$.
Choose its parameters and boundary deformations below $1/l$ on
$B_{R_l}$ as well.
The assumptions on $U_l$ give uniform $H^1$ bounds for $W_l$ on
every fixed smaller ball. Lemma~\ref{c:lem:compact} and a diagonal
extraction give the stated strong and locally uniform convergence.
Because $W_l$ are admissible normalized data, their limit belongs
to $\cC(G)$ by definition; the same limit is obtained for $U_l$.

If transformations $c_l,s_l$ vary with $l$, first transform the
$l$th member and only then choose its approximant. For each fixed
$l$, all factors in \eqref{eq:class-rescaling} are fixed. Hence its
errors, its deformation, and its approximation in the transformed
norms can be made smaller than $1/l$. No uniform bound for
$c_l,s_l$ is needed for that choice.
\end{proof}

\begin{proposition}[Uniform annular rigidity]\label{c:prop:annular}
For each $\delta>0$ there is $C_\delta$ such that every
$U\in\cC(G)$, where $G\supset B_2^+$, with
$\int_{B_1^+}|DU|^2\ge\delta\int_{B_2^+}|DU|^2$ satisfies
\begin{equation}\label{c:annular}
 \int_{B_{3/2}^+}|DU|^2\dd
 \le C_\delta\int_{B_{3/2}^+\setminus B_1^+}|x\cdot DU|^2\dd.
\end{equation}
The constants are uniform for normalizations of the fixed domain and
data. They do not depend on a $C^1$ compactness bound for the normalized
reactions.
\end{proposition}
\begin{proof}
If false, normalize a sequence of members of $\cC(B_2^+)$ by
its gradient norm on $B_{3/2}^+$ so that this energy is one
and its annular radial energy tends to zero. The rescaling
assertion of Lemma~\ref{lem:class-closure} preserves the class.
The energy-ratio condition bounds its energy on
$B_2^+$ by $1/\delta$. We keep strict gaps between the radii used here. Choose one
stable approximant for each member, within $1/j$ in the $H^1$ norm
of zero extensions on $B_{15/8}$, and with all transformed errors
and geometric deformations below $1/j$. Its energy on $B_{15/8}$
is bounded by $2/\delta+1$ for large $j$. Zero-set Poincar\'e
controls its $L^2$ norm on the same ball. Lemma~\ref{c:lem:compact}
with outer radius $15/8$ then gives strong convergence on
$B_{7/4}$, which contains
$\overline{B_{3/2}}$. This diagonal sequence retains energy tending
to one on $B_{3/2}^+$ and has annular radial energy tending to zero.

Lemma~\ref{c:lem:dilation} makes its nonnegative superharmonic limit
zero on $B_{3/2}^+\setminus\overline{B_1^+}$. The strong minimum
principle makes that limit zero on the connected $B_{7/4}^+$ as well.
Strong energy convergence contradicts its unit energy. This proves
\eqref{c:annular}.
\end{proof}

\section{Boundary regularity without convexity}\label{sec:boundary-decay}
\subsection{The geometric inequality and half-space energy decay}
\label{c:sec:liouville}
The weighted radial estimate gives the same dimension threshold
as the classical stable interior estimates used above. We record
the geometric inequality explicitly, including why its calculation
does not use the sign of the solution or convexity of the reaction.

On a $C^3$ boundary cap represented as a $\vartheta$-deformation
of a half-ball, a classical stable Dirichlet solution satisfies
\begin{align}\label{c:geo}
 \int\bigl[&((n-2)\eta+2x\cdot D\eta)\eta|DU|^2
       -2(x\cdot DU)DU\cdot D(\eta^2)
       -|x\cdot DU|^2|D\eta|^2\bigr]\dd\\
 &\le C\vartheta\int|DU|^2
       \bigl(\eta^2+|x||D(\eta^2)|+|x|^2|D\eta|^2\bigr)\dd.
 \nonumber
\end{align}
This follows from the calculation in \cite[Lemma 6.2]{CFRS};
we record why its use here is sign independent. In a chart centered at the origin, let $\Phi$ flatten the boundary and use
$X(x)=D\Phi(\Phi^{-1}x)\Phi^{-1}x$. This field is tangent to the
physical boundary and obeys
$|X-x|\le C\vartheta|x|^2$,
$|DX-I|\le C\vartheta|x|$, and $|D^2X|\le C\vartheta$.
Use $(X\cdot DU)\eta$, which has zero boundary trace, in stability.
For $c=X\cdot DU$ the differentiated equation is
\[
 \Delta c+h'(U)c=2DX:D^2U+\Delta X\cdot DU.
\]
To display the cancellation, put $S=(DX+DX^T)/2$. Then
$\Delta c+h'(U)c=2\operatorname{div}(S DU)
+(\Delta X-2\operatorname{div}S)\cdot DU$, while
\[
 \operatorname{div}\{2cS DU-(S DU\cdot DU)X\}
 =2c\operatorname{div}(S DU)+(2-n)|DU|^2
   +O(\vartheta|DU|^2).
\]
The field $X$ and $c$ have zero normal flux and zero trace,
respectively, on the physical boundary. Integration against $\eta^2$
therefore bounds all remaining terms by the right side of
\eqref{c:geo}, using the displayed estimates on $X$.
In particular no Hessian norm of $U$ remains in the error.
No inequality involving $U$, $h$, or $h''$ is used in this calculation.
It therefore holds for signed solutions and the reactions under
consideration. On shrinking charts $\vartheta\to0$.

If a stable finite-energy limit is classical up to the boundary except
at its center, insert an additional cutoff vanishing on $B_s$.
In \eqref{c:geo}, every additional error is bounded by
$C\int_{B_{2s}}|DU|^2$, because the factors $x$ cancel its
$s^{-1}$ derivatives. Let $s\downarrow0$. Thus the same inequality
holds across this single boundary point. This observation concerns
the dilation-centered inequality; it does not justify an arbitrary
constant-vector Rellich identity at the singular point. For the weak
limit of Section~\ref{sec:boundary-flux}, that identity is proved
separately in Lemma~\ref{c:lem:limit-flux}.

\begin{lemma}[Flat radial estimate]\label{c:lem:radial}
Suppose $U\in H^1_{\rm loc}(\overline{\R^n_+})$ satisfies the
flat form of \eqref{c:geo}, with zero trace on the plane. For
$3\le n\le9$,
\begin{equation}\label{c:radial}
 \mathcal R(r):=\int_{B_r^+}|x|^{2-n}U_r^2\dd
 \le Cr^{2-n}\int_{B_{2r}^+\setminus B_r^+}|DU|^2\dd.
\end{equation}
\end{lemma}
\begin{proof}
Use a radial outer cutoff equal to one on $B_r$, supported in
$B_{2r}$, times $\min\{|x|^{(2-n)/2},s^{(2-n)/2}\}$ in the
flat inequality. The coefficient of the radial term is
$(n-2)(10-n)/4>0$. The regularized inner term has a favorable
nonnegative contribution; the outer errors are bounded by the
right side of \eqref{c:radial}. Let $s\downarrow0$ by monotone
convergence. This is the centered sign-free calculation in
\cite[(6.6)]{CFRS}; see also \cite[Proposition II.1]{Cabre}.
\end{proof}

\begin{lemma}[Discrete energy decay]\label{c:lem:discrete}
There are $\beta>0$ and $C$ such that every $U\in\cC(\R^n_+)$
satisfying the flat geometric inequality obeys
\begin{equation}\label{c:decay-limit}
 r^{2-n}\int_{B_r^+}|DU|^2\dd
 \le C(r/R)^\beta R^{2-n}\int_{B_{2R}^+}|DU|^2\dd,
 \qquad 0<r<R.
\end{equation}
In particular, if $\int_{B_R^+}|DU|^2\le C_0R^{n-2+2\gamma}$
for $R\ge1$ with $2\gamma<\beta$, then $U=0$.
\end{lemma}
\begin{proof}
Fix $R$, put $r_j=2^{-j}R$, and set
$a_j=r_j^{2-n}\int_{B_{r_j}^+}|DU|^2$, $b_j=\mathcal R(r_j)$.
Lemma~\ref{c:lem:radial} and energy inclusion imply, for a fixed $L$,
\begin{equation}\label{c:discrete-1}
 b_j\le b_{j-1},\qquad a_j+b_j\le La_{j-1}.
\end{equation}
If $a_j\ge a_{j-1}/2$, the ratio of the unscaled energies on
$B_{r_j}^+$ and $B_{2r_j}^+$ is at least $2^{1-n}$.
Apply Proposition~\ref{c:prop:annular} after dilation. On the fixed
annulus its unweighted radial expression is comparable with the
weighted one, so
\begin{equation}\label{c:discrete-2}
 a_j\ge\tfrac12a_{j-1}\quad\Longrightarrow\quad
 a_j\le C(b_{j-1}-b_j),\qquad
 b_j\le L'(b_{j-1}-b_j).
\end{equation}
For the second inequality use $b_j\le La_{j-1}\le2La_j$.

By \eqref{c:discrete-1} and the second implication in
\eqref{c:discrete-2}, the sequences $a_j,b_j$ satisfy the hypotheses
of \cite[Lemma 3.2]{CFRS} with the constant $\max\{L,L'\}$. Hence
$b_j\le C\theta_0^j(a_0+b_0)$ for some $\theta_0\in(0,1)$.

In both alternatives of \eqref{c:discrete-2},
$a_j\le\tfrac12a_{j-1}+Cb_{j-1}$. Summing this recurrence
gives $a_j\le C\theta_1^j(a_0+b_0)$ for some
$\theta_1\in(0,1)$. The radial estimate bounds
$a_0+b_0$ by $CR^{2-n}\int_{B_{2R}^+}|DU|^2$. Interpolating dyadic radii proves
\eqref{c:decay-limit} with $\beta=-\log_2\theta_1>0$.
For the last assertion let $R\to\infty$ in
\eqref{c:decay-limit}; its right side is $O(R^{2\gamma-\beta})$.
The gradient vanishes, and the zero trace fixes the constant as zero.
\end{proof}

\subsection{Uniform decay on a classical stable boundary cap}
\label{c:sec:stable-boundary}
We now perform the energy blow-up. This step has no assumption
about regularity of a weak limit.

\begin{theorem}[Local boundary energy estimate]\label{c:thm:stable-cap}
Let $3\le n\le9$ and let $\Omega\subset\R^n$ be a bounded domain of
class $C^3$. There are $\gamma\in(0,1)$, $C$, and $R_*>0$, depending
only on $n$ and $\Omega$, with the following property. Let $u$ be as in
Theorem~\ref{thm:boundary-intro}, with
reaction $f$ and constants $M$, $K$. Suppose that $u$ is stable in
$\Omega\cap B_{2R}(a)$, $a\in\partial\Omega$, $0<R\le R_*$, and
$C^1$ up to the physical boundary there. Then
\begin{equation}\label{c:stable-cap-general}
 r^{2-n}E_a(r)\le C(r/R)^{2\gamma}\Theta^2,\qquad
 \Theta^2=R^{2-n}E_a(2R)+K^2R^2,\qquad 0<r\le R.
\end{equation}
In particular, for admissible solutions stable in
$\Omega\cap B_{2R}(a)$,
\begin{equation}\label{c:stable-cap}
 r^{2-n}E_a(r)
 \le C(r/R)^{2\gamma}\bigl[R^{2-n}E_a(2R)+R^2\bigr],
 \qquad 0<r\le R,
\end{equation}
with $C$ depending also on the fixed data.
\end{theorem}
\begin{proof}
Choose $\gamma<1$ with $0<2\gamma<\beta$, where $\beta$ is the exponent
of Lemma~\ref{c:lem:discrete}. If $f\ge0$, take $M=K=0$.
If $\Theta=0$, zero energy and the physical zero trace make $u=0$
on the cap, and the conclusion is immediate. Otherwise normalize by
\[
 B=\Theta,\qquad v(y)=B^{-1}u(a+RO_ay),
\]
so that $E_v(2)\le1$.
Suppose \eqref{c:stable-cap-general} fails for
every constant. Then there is a sequence, in which $f$, $M$, $K$, $u$,
$a$, and $R$ may all vary, with
\[
 T_j=\max_{0<s\le1}s^{-n+2-2\gamma}E_{v_j}(s)\to\infty.
\]
Since $v_j$ is $C^1$ up to the boundary near the origin, the
expression tends to zero as $s\to0$, so the maximum is attained at
some $\rho_j$, and necessarily $\rho_j\to0$. Set
\[
 A_j^2=\rho_j^{2-n}E_{v_j}(\rho_j)=\rho_j^{2\gamma}T_j,
 \qquad W_j(x)=A_j^{-1}v_j(\rho_jx).
\]
This is a normalization of $u_j$ at physical radius $R_j\rho_j$ and
amplitude $B_jA_j$. It has unit energy on $B_1$, and maximality of $T_j$
gives
\begin{equation}\label{c:record-growth}
 E_{W_j}(L)\le L^{n-2+2\gamma}\qquad
 (1\le L\le1/\rho_j).
\end{equation}
Since $M_jR_j\le K_jR_j\le B_j$ unless $M_j=0$, the quantities in
\eqref{c:sizes-general} at radius $R_j\rho_j$ and amplitude $B_jA_j$ are
at most
\[
 C\frac{\rho_j}{A_j},\qquad R_*\frac{\rho_j^2}{A_j},\qquad
 R_*\frac{\rho_j^2}{A_j},
\]
which tend to zero because $A_j=\rho_j^\gamma\sqrt{T_j}$ and $\gamma<1$.
Lemma~\ref{lem:normalized-availability} therefore applies.

Lemma~\ref{c:lem:compact} and a diagonal extraction give strong local
energy convergence, including the boundary, to some $W\in\cC(\R^n_+)$
with $E_W(1)=1$. The $C^3$ deformation parameter at physical scale
$R_j\rho_j$ tends to zero, and \eqref{c:geo} holds for each $W_j$
because $u_j$ is $C^1$ up to the boundary on the cap; strong gradient
convergence gives its flat form for $W$. The growth
\eqref{c:record-growth} also passes to the limit.
Lemma~\ref{c:lem:discrete} makes $W=0$, a contradiction. The constants
depend only on $n$ and $\Omega$, because the class $\cC$ and the
exponent $\beta$ do not depend on the reactions.

For an admissible solution, the estimate applies to $\lambda f$ with
$M$ replaced by $\lambda M$, and $K\le\Lambda M+\Lambda\max_{\mathcal K}f(0)$.
Then $\Theta^2\le C(R^{2-n}E_a(2R)+R^2)$, which gives
\eqref{c:stable-cap}.
\end{proof}

\begin{proof}[Proof of Theorem~\ref{thm:boundary-intro}]
The first estimate in \eqref{eq:boundary-intro} is
Theorem~\ref{c:thm:stable-cap}. Neither the Morse index nor
the supercritical inequality nor convexity of $\Omega$ enters
Sections~\ref{sec:stable-normalizations} and~\ref{sec:boundary-decay}
up to this point, and the Green, Whitney, and layer estimates of
Section~\ref{sec:stable-inputs} that they use hold on every bounded
$C^3$ domain.

For the growth bound, let $x\in\Omega\cap B_{R/4}(a)$, $t=\delta(x)$,
and let $b\in\partial\Omega$ be a nearest point to $x$. Then
$t\le|x-a|<R/4$ and $|b-a|<R/2$, so $u$ is stable in
$\Omega\cap B_R(b)$, and the first estimate, applied at $b$ with radius
$R/2$, gives
\[
 (2t)^{2-n}E_b(2t)\le C(t/R)^{2\gamma}\bigl[R^{2-n}E_b(R)+K^2R^2\bigr]
 \le C(t/R)^{2\gamma}\Theta^2 .
\]
For $R_*$ small, $B_{2t}(b)\setminus\Omega$ contains a fixed fraction
of $B_{2t}(b)$, and zero-set Poincar\'e gives
$t^{-n}\int_{\Omega\cap B_{2t}(b)}|u|\le C(t^{2-n}E_b(2t))^{1/2}$.
Proposition~\ref{i:prop:HZZ} on the stable ball
$B_{t/2}(x)\subset B_{2t}(b)$, with $m=M$, yields
\[
 |u(x)|\le C\Bigl(t^{-n}\int_{B_{t/2}(x)}|u|+Mt^2\Bigr)
 \le C(t/R)^\gamma\Theta+CKR^2(t/R)^2.
\]
Since $KR^2\le R_*\Theta$ and $(t/R)^2\le(t/R)^\gamma$, this is the second
estimate in \eqref{eq:boundary-intro}. If $f\ge0$, then $M=0$ and the
last term is absent.
\end{proof}

\begin{proof}[Proof of Theorem~\ref{thm:stable-signed}]
As in Proposition~\ref{prop:stable-global-energy}, each solution is
regular enough up to the boundary for the preceding arguments.
Put $N=\|u\|_{L^1(\Omega)}+K$, and take $M=0$ in the nonnegative
case. Proposition~\ref{prop:stable-global-energy} gives
$\|Du\|_2\le CN$. All constants below depend only on $n,\Omega$.
Fix $0<R_1\le R_*$, uniformly over the boundary centers. For
$b\in\partial\Omega$,
\[
 R_1^{2-n}E_b(2R_1)+K^2R_1^2\le CN^2.
\]
If $\delta(x)<R_1/4$, let $b$ be a nearest boundary point and
apply Theorem~\ref{thm:boundary-intro} at $b$ with $R=R_1$.
It gives $|u(x)|\le C\delta(x)^\gamma N$.
If $\delta(x)\ge R_1/4$, Proposition~\ref{i:prop:HZZ} on a fixed
interior ball about $x$ gives $|u(x)|\le CN$. Increasing the
constant, we therefore have
\begin{equation}\label{c:growth-L1}
 |u(x)|\le C\delta(x)^\gamma N\qquad(x\in\Omega).
\end{equation}

Let $\alpha_n$ be the exponent of Proposition~\ref{i:prop:HZZ}
and set $\beta=\min\{\alpha_n,\gamma\}$. For $x,z\in\Omega$ assume
$\delta(x)\ge\delta(z)$. If $|x-z|<\delta(x)/4$, apply that
proposition on $B_\rho(x)$, $\rho=\delta(x)/2$.
Every point of this ball has distance at most $3\delta(x)/2$ to
the boundary. Thus \eqref{c:growth-L1}, $M\le K$, and scaling yield
\begin{align*}
 |u(x)-u(z)|
 &\le C\left(\frac{|x-z|}{\delta(x)}\right)^{\alpha_n}
       \left(\delta(x)^\gamma N+M\delta(x)^2\right)\\
 &\le C|x-z|^\beta\delta(x)^{\gamma-\beta}N
 \le C|x-z|^\beta N.
\end{align*}
If $|x-z|\ge\delta(x)/4$, then
$\delta(z)\le\delta(x)\le4|x-z|$, and \eqref{c:growth-L1} gives
$|u(x)-u(z)|\le C|x-z|^\beta N$. The same bound with one point
on the boundary follows from \eqref{c:growth-L1} and the zero
boundary value. Together with the supremum and energy bounds, this
proves \eqref{eq:stable-global} with exponent $\beta$.
\end{proof}

\begin{proof}[Proof of Corollary~\ref{cor:extremal-nonconvex}]
We include the branch construction to specify where convexity is
unnecessary. Since $f(0)>0$, setting $f(t)=f(0)\exp(f'(0)t/f(0))$ for $t<0$
gives a positive, nondecreasing $C^1$ extension to $\mathbb R$, which
we fix; only nonnegative values of the solutions matter.
A small positive multiple of the torsion function is a supersolution
when $\lambda$ is sufficiently small, while zero is a subsolution.
Monotone iteration gives a positive classical solution. Moreover
$c=\inf_{t>0}f(t)/t>0$ by positivity and superlinearity.
Testing any positive solution against the first Dirichlet
eigenfunction shows $\lambda c\le\lambda_1(\Omega)$.
Consequently $0<\lambda^*<\infty$.

For $\lambda<\lambda^*$, a solution at a larger parameter is a
supersolution. Iteration from zero produces the least solution
$u_\lambda$, and comparison of these iterations shows that
$u_\lambda$ increases with $\lambda$.
It is stable. Indeed, if the first eigenvalue $\mu$ of
$-\Delta-\lambda f'(u_\lambda)$ were negative, let $\varphi>0$ be
its first eigenfunction. The Hopf lemma gives
$u_\lambda\ge c_\lambda\varphi$. For sufficiently small
$\varepsilon>0$, the function $u_\lambda-\varepsilon\varphi$
is nonnegative and, by the uniform continuity of $f'$ on the
attained compact interval,
\[
 -\Delta(u_\lambda-\varepsilon\varphi)
       -\lambda f(u_\lambda-\varepsilon\varphi)
 =-\varepsilon\mu\varphi+o(\varepsilon\varphi)>0.
\]
Iteration below this supersolution contradicts the minimality of
$u_\lambda$. Thus $\mu\ge0$.

Normalize the first eigenfunction $\varphi_1$ by
$\int_\Omega\varphi_1=1$. For
$\lambda^*/2\le\lambda<\lambda^*$, superlinearity gives a fixed
$B\ge0$ such that
$\lambda f(t)\ge2\lambda_1t-B$ for all $t\ge0$. Testing yields
\[
 \lambda_1\int_\Omega u_\lambda\varphi_1
 =\lambda\int_\Omega f(u_\lambda)\varphi_1
 \ge2\lambda_1\int_\Omega u_\lambda\varphi_1-B.
\]
Hence the weighted $L^1$ norm is bounded uniformly.
Each $u_\lambda$ is the positive Green potential of
$\lambda f(u_\lambda)\ge0$. Lemma~\ref{lem:green-weighted-L1}
therefore gives a uniform unweighted $L^1$ bound directly.
Theorem~\ref{thm:stable-signed}, applied to the reaction $\lambda f$,
now gives a uniform $L^\infty$ bound, with no convexity assumption.
Global $W^{2,p}$ estimates first give a uniform $C^1$ bound.
The functions $\lambda f(u_\lambda)$ are then uniformly Lipschitz,
so global Schauder estimates give a uniform
$C^{2,\sigma}(\overline\Omega)$ bound for every $\sigma<1$.
Compactness and monotonicity identify the entire limit in $C^2$.
The equation and stability pass to the limit, proving the assertions
about $u^*$.
\end{proof}

\begin{remark}\label{rem:no-HZZ}
When $f\ge0$, every reaction to which Proposition~\ref{i:prop:HZZ} is
applied in the proofs of Theorem~\ref{c:thm:stable-cap},
Theorem~\ref{thm:boundary-intro}, Proposition~\ref{prop:stable-global-energy},
and Theorem~\ref{thm:stable-signed}
is nonnegative: the normalized data have $m_j=0$. For such reactions the
proposition is \cite[Theorem 1.2]{CFRS}. The nonnegative case of
Theorem~\ref{thm:stable-signed} and Corollary~\ref{cor:extremal-nonconvex}
therefore depends only on \cite{CFRS} and on the arguments of this paper.
\end{remark}

\section{A priori energy bounds}\label{sec:energy-bounds}
We now turn to the finite-index problem stated in the introduction.
The following global energy estimate needs only a star-shaped domain;
the localized argument below uses a curvature error and needs no
convexity.
\subsection{Global energy and flux}
We begin with the part of the argument that does not use stability. A Pohozaev estimate on a star-shaped domain gives the uniform input needed for the stable-ball estimate of Proposition~\ref{i:prop:HZZ}.

\begin{theorem}[Energy and supercritical Lebesgue bounds]\label{i:thm:energy}
Suppose \eqref{i:eq:H}--\eqref{i:eq:super} hold and $\Omega$ is bounded, $C^2$, and star-shaped with respect to an interior point. Every classical Dirichlet solution of \eqref{i:eq:PDE} satisfies
\begin{equation}\label{i:eq:energy}
 \|u_-\|_{L^\infty(\Omega)}\le \mathsf D,\qquad
 \int_\Omega|\nabla u|^2\,dx\le C\lambda,\qquad
 \int_\Omega |u|^q\,dx\le C,
\end{equation}
where $\mathsf D=\Lambda M\|\tau\|_\infty$, $-\Delta\tau=1$ in $\Omega$, $\tau=0$ on $\partial\Omega$, and the constants are uniform over the prescribed family. No index bound is needed.
\end{theorem}
\begin{proof}
Since $f\ge-M$, the maximum principle applied to $u+\lambda M\tau$ gives $u\ge-\lambda M\tau\ge-\mathsf D$. Compactness of $\mathcal K$ in $C^1_{\rm loc}$ and \eqref{i:eq:super} yield a uniform constant $C_*$ with
\begin{equation}\label{i:eq:coercivity}
 tf(t)-qF(t)\ge-C_*\qquad(t\ge-\mathsf D,\ f\in\mathcal K).
\end{equation}
Indeed this is immediate for $t\ge t_0$, and the expression is uniformly bounded below on $[-\mathsf D,t_0]$. Set $E=\int_\Omega|\nabla u|^2$. Testing the equation by $u$ shows
\begin{equation}\label{i:eq:testu}
 E=\lambda\int_\Omega uf(u)\ge q\lambda\int_\Omega F(u)-C_*\lambda|\Omega|.
\end{equation}
After translating the origin to a star-center, the Pohozaev identity gives
\begin{equation}\label{i:eq:pohoz}
 \frac{n-2}{2}E-n\lambda\int_\Omega F(u)
 =-\frac12\int_{\partial\Omega}(x\cdot\nu)(\partial_\nu u)^2\,dS\le0.
\end{equation}
Therefore $\lambda\int F(u)\ge(n-2)E/(2n)$, so \eqref{i:eq:testu} implies
\[
 \left(\frac{q(n-2)}{2n}-1\right)E\le C_*\lambda|\Omega|.
\]
The coefficient is positive, which proves $E\le C\lambda$.

Since $f'(t)\ge0$ and $f(0)\ge c_0$, we have $F(t_0)\ge c_0t_0>0$. From \eqref{i:eq:super} and $F'=f$, integration of $F'/F\ge q/t$ on $[t_0,\infty)$ yields a uniform $c>0$ such that
\begin{equation}\label{i:eq:power}
 f(t)\ge c t^{q-1}\quad(t\ge0).
\end{equation}
On $[-\mathsf D,0]$, the quantity $tf(t)$ is uniformly bounded below. Thus
\[
 \lambda c\int_\Omega(u_+)^q\le\lambda\int_\Omega uf(u)+C\lambda|\Omega|=E+C\lambda|\Omega|\le C\lambda.
\]
For $\lambda>0$, divide by $\lambda$. The case $\lambda=0$ gives $u\equiv0$. Finally $u_-\le \mathsf D$ gives the $L^q$ bound for $u$.
\end{proof}

\begin{corollary}[Uniform boundary flux]\label{i:cor:flux}
On any bounded $C^2$ domain, a classical solution of
\eqref{i:eq:PDE} under \eqref{i:eq:H}--\eqref{i:eq:super} satisfies
\[
 \int_{\partial\Omega}|\partial_\nu u|^2\,dS
       \le C\left(\int_\Omega|Du|^2+\lambda\right).
\]
Under the star-shapedness assumption of
Theorem~\ref{i:thm:energy}, the right side is bounded by $C\lambda$.
Strict star-shapedness is not required for this consequence.
\end{corollary}
\begin{proof}
The lower bound for $u$ and compactness of the reaction family give
$|F(u)|\le q^{-1}uf(u)+C$. Hence the energy test yields
$\lambda\int_\Omega|F(u)|\le q^{-1}E+C\lambda$.
Choose a smooth vector field $X$ with $X\cdot\nu\ge1$ on
$\partial\Omega$. As in the Rellich calculation in
Proposition~\ref{prop:stable-global-energy}, its identity bounds
the squared normal trace by $C(E+\lambda\int|F(u)|)$.
This proves the first bound without any star-shapedness assumption.
Theorem~\ref{i:thm:energy} gives $E\le C\lambda$ on a star-shaped
domain and yields the last assertion.
\end{proof}

\paragraph{Integral input on a general smooth domain.}
For the remainder of this section and in
Sections~\ref{sec:interior-theory}--\ref{sec:proof-global},
$\Omega$ may be any bounded $C^3$ domain. We consider admissible
solutions satisfying \eqref{eq:uniform-inputs} with the same $A_0$;
constants may also depend on $A_0$. Theorem~\ref{i:thm:energy}
provides this input on star-shaped domains. The torsion comparison
$u\ge-\lambda M\tau\ge-\mathsf D$ holds on every domain considered
here.

\subsection{Quantitative energy decay up to the boundary}\label{i:sec:hole}
The supercritical $L^q$ bound in \eqref{eq:uniform-inputs}
can be coupled to a \emph{localized} Pohozaev identity. Unlike a pure
concentration--compactness argument, the resulting estimate has an explicit
positive power of the radius. It is independent of the Morse index and remains
valid for balls intersecting the boundary.

\begin{theorem}[Boundary-inclusive Dirichlet-energy decay]\label{i:thm:hole}
Assume \eqref{i:eq:PDE}--\eqref{i:eq:super} and
\eqref{eq:uniform-inputs} on a bounded $C^3$ domain. Put
\[
 \sigma=n-2-\frac{2n}{q}>0.
\]
There exist $\theta\in(0,1)$ and $r_*>0$, depending only on the fixed data,
with the following property. For every $a\in\overline\Omega$ and
$0<s<r_*/8$, writing
$\mathcal E_a(s)=\int_{\Omega\cap B_s(a)}|\nabla u|^2\,dx$, one has
\begin{equation}\label{i:eq:hole}
 \mathcal E_a(s)\le\theta\mathcal E_a(16s)+Cs^{\sigma}.
\end{equation}
In particular, there are $\kappa>0$ and $C_\kappa<\infty$, independent of
$u,f,\lambda$ and $a$, such that
\begin{equation}\label{i:eq:power-decay}
 \sup_{a\in\overline\Omega}\int_{\Omega\cap B_s(a)}
 |\nabla u|^2\,dx\le C_\kappa s^\kappa,
 \qquad 0<s<r_*.
\end{equation}
Any $0<\kappa<\min\{\sigma,-\log\theta/\log 16\}$ is admissible.
No assumption on the Morse index is used.
\end{theorem}
\begin{proof}
All constants are uniform over the solution family. The torsion
comparison, compactness of $\mathcal K$, and the supercritical
inequality give a fixed $K_0$ such that
\begin{equation}\label{i:eq:pointwise-both}
 tf(t)\ge-K_0,\qquad
 |F(t)|\le q^{-1}tf(t)+K_0\qquad(t\ge-\mathsf D).
\end{equation}
For $t\ge t_0$ this follows from $F(t)\ge0$ and
\eqref{i:eq:super}; the remaining interval is compact.

We first record the control of the physical boundary term without
convexity. A bounded $C^2$ domain has a uniform exterior sphere
radius $\rho>0$. If $x\in\partial\Omega$ and
$a\in\overline\Omega$, then
$|a-x-\rho\nu(x)|^2\ge\rho^2$. Expanding gives
\begin{equation}\label{eq:boundary-support-error}
 (x-a)\cdot\nu(x)\ge-C_\Omega|x-a|^2.
\end{equation}
We will only use this bound when $|x-a|\le2r$.

For small $r$, a local Rellich identity also gives
\begin{equation}\label{eq:local-flux-unscaled}
 \int_{\partial\Omega\cap B_{2r}(a)}|\partial_\nu u|^2\,\mathrm{d}S
 \le \frac Cr\int_{\Omega\cap B_{4r}(a)}
             (|Du|^2+\lambda|F(u)|)\,\mathrm{d}x.
\end{equation}
If the patch is nonempty, choose a nearest boundary point $b$ to
$a$ and put $e=\nu(b)$. All normals on
$\partial\Omega\cap B_{4r}(a)$ have $e\cdot\nu\ge1/2$ for small
$r$, since $|a-b|\le2r$. Apply the Rellich identity with
$X=\eta e$, where $\eta\ge0$, $\eta=1$ on $B_{2r}(a)$,
$\eta$ is supported in $B_{4r}(a)$, and $|D\eta|\le C/r$.
The boundary integrand is
$\frac12(X\cdot\nu)(\partial_\nu u)^2$, since $F(0)=0$.
The bulk integrand is bounded by
$C r^{-1}(|Du|^2+\lambda|F(u)|)$, which proves the estimate.
For an empty boundary patch its left side is zero.

Fix $a\in\overline\Omega$ and small $r>0$. Balls below are centered
at $a$. Choose a radial cutoff $\chi$, equal to one on $B_r$,
supported in $B_{2r}$, with $0\le\chi\le1$ and
$|D\chi|\le C/r$. Put $X=x-a$ and
\[
 P=(X\cdot Du)Du-\tfrac12X|Du|^2+\lambda F(u)X.
\]
The localized Pohozaev identity and
\eqref{eq:boundary-support-error} give
\begin{align*}
 \frac{n-2}{2}\int_\Omega\chi|Du|^2
 &\le n\lambda\int_\Omega\chi F(u)+\int_\Omega P\cdot D\chi
       +Cr^2\int_{\partial\Omega\cap B_{2r}}|\partial_\nu u|^2\,\mathrm{d}S.
\end{align*}
The cutoff term is bounded by
$C\int_{\Omega\cap(B_{2r}\setminus B_r)}(|Du|^2+\lambda|F(u)|)$.
Use \eqref{eq:local-flux-unscaled} for the last term and test the
PDE with $u\chi$. The bound \eqref{i:eq:pointwise-both}, with
$\sigma/2=(n-2)/2-n/q>0$, yields
\begin{align}\label{i:eq:pre-hole}
 \frac\sigma2\int_\Omega\chi|Du|^2
 &\le C\int_{\Omega\cap(B_{2r}\setminus B_r)}
                 (|Du|^2+\lambda|F(u)|)
      +\frac Cr\int_{\Omega\cap(B_{2r}\setminus B_r)}|u||Du|\nonumber\\
 &\quad+Cr\int_{\Omega\cap B_{4r}}(|Du|^2+\lambda|F(u)|)+Cr^n.
\end{align}
The $L^q$ part of \eqref{eq:uniform-inputs} gives
\begin{equation}\label{i:eq:small-L2}
 r^{-2}\int_{\Omega\cap B_{8r}(a)}u^2
 \le Cr^{n-2-2n/q}=Cr^\sigma.
\end{equation}
Thus Young's inequality controls the mixed term in
\eqref{i:eq:pre-hole} by
$C(\mathcal E_a(2r)-\mathcal E_a(r))+Cr^\sigma$.

For the potential in the curvature error, choose a cutoff $\zeta$
equal to one on $B_{4r}$, supported in $B_{8r}$, with
$|D\zeta|\le C/r$. Testing with $u\zeta^2$ and using
\eqref{i:eq:pointwise-both} and \eqref{i:eq:small-L2} gives
\[
 \lambda\int_{\Omega\cap B_{4r}}|F(u)|
 \le q^{-1}\lambda\int_\Omega\zeta^2uf(u)+Cr^n
 \le C\mathcal E_a(8r)+Cr^\sigma.
\]
The entire curvature error is therefore at most
$Cr\mathcal E_a(8r)+Cr^{\sigma+1}$.

For the potential on the shell, choose
$\psi\in C_c^\infty(B_{4r}\setminus\overline{B_{r/2}})$,
$\psi=1$ on $B_{2r}\setminus B_r$, with
$0\le\psi\le1$ and $|D\psi|\le C/r$.
The lower bound for $uf(u)$ in \eqref{i:eq:pointwise-both} and the
test $u\psi^2$ give
\begin{align*}
 \lambda\int_{\Omega\cap(B_{2r}\setminus B_r)}uf(u)
 &\le\lambda\int_\Omega\psi^2uf(u)+Cr^n\\
 &=\int_\Omega\psi^2|Du|^2+2\int_\Omega u\psi Du\cdot D\psi+Cr^n\\
 &\le C\bigl(\mathcal E_a(4r)-\mathcal E_a(r/2)\bigr)+Cr^\sigma.
\end{align*}
The same upper bound holds for the shell integral of
$\lambda|F(u)|$. Substitution into \eqref{i:eq:pre-hole} gives
\[
 \frac\sigma2\mathcal E_a(r)
 \le C\bigl(\mathcal E_a(4r)-\mathcal E_a(r/2)\bigr)
       +Cr\mathcal E_a(8r)+Cr^\sigma.
\]
Use $\mathcal E_a(r)\ge\mathcal E_a(r/2)$ and put $s=r/2$.
After enlarging the outer energy to $\mathcal E_a(16s)$, this gives
\[
 \mathcal E_a(s)\le(\theta_0+C_1s)\mathcal E_a(16s)+Cs^\sigma,
 \qquad \theta_0=\frac{2C}{2C+\sigma}<1.
\]
Reduce $r_*$ so that the coefficient is at most
$\theta=(1+\theta_0)/2<1$ on the stated range. This proves
\eqref{i:eq:hole}.

Iterate on $s,16s,\ldots,16^js$ until a fixed small radius is
reached. The energy part of \eqref{eq:uniform-inputs} and a geometric-series estimate
give \eqref{i:eq:power-decay} for every
$\kappa<\min\{\sigma,-\log\theta/\log16\}$.
All choices were uniform in $a$, including when the ball intersects
the physical boundary. Larger radii below $r_*$ are absorbed by
increasing $C_\kappa$.
\end{proof}

\begin{corollary}[Uniform nonconcentration, with a modulus]\label{i:cor:quant-no-atoms}
Under the hypotheses of Theorem~\ref{i:thm:hole}, for any sequence of
admissible solutions $u_j$ and any $a_j\in\overline\Omega$,
$r_j\downarrow0$, one has
\[
 \int_{\Omega\cap B_{r_j}(a_j)}|\nabla u_j|^2
 \le C_\kappa r_j^\kappa\longrightarrow0.
\]
Consequently, every weak-star limit of the Dirichlet-energy measures on
$\overline\Omega$ is non-atomic. The conclusion does not require a bounded
Morse index.
\end{corollary}
\begin{corollary}[Decay of the reaction-energy measures]
\label{i:cor:reaction-decay}
Under the hypotheses of Theorem~\ref{i:thm:hole}, after possibly reducing
$\kappa>0$, one also has
\begin{equation}\label{i:eq:reaction-decay}
 \sup_{a\in\overline\Omega}\int_{\Omega\cap B_r(a)}
 \lambda\bigl(|f(u)|+|u f(u)|+|F(u)|\bigr)\,dx
 \le Cr^\kappa\qquad (0<r<r_*).
\end{equation}
Thus the source, reaction-energy, and potential measures have a common
uniform power-decay modulus, independent of the Morse index.
\end{corollary}
\begin{proof}
Take $\chi$ equal to one on $B_r(a)$, supported in $B_{2r}(a)$,
$|\nabla\chi|\le C/r$, and use $u\chi$ as a test. Then
\[
 \lambda\int\chi u f(u)
 =\int\chi|\nabla u|^2+\int u\nabla u\cdot\nabla\chi
 \le Cr^\kappa+Cr^{(\sigma+\kappa)/2}
 \le Cr^\kappa,
\]
where the last inequality follows by choosing $\kappa<\sigma$ and using
\eqref{i:eq:small-L2} and \eqref{i:eq:power-decay}.
Since $uf(u)\ge-K$ on the range of $u$, we infer
$\lambda\int_{\Omega\cap B_r(a)}|u f(u)|\le Cr^\kappa+Cr^n$.
The bound for $\lambda|F(u)|$ follows from
\eqref{i:eq:pointwise-both}. Finally, uniformly for $t\ge-\mathsf D$,
$|f(t)|\le |tf(t)|+K_1$: this is immediate for $|t|\ge1$,
while the compact interval $[-\mathsf D,1]$ is handled using
$C^1_{\rm loc}$ compactness. This gives the remaining source bound.
\end{proof}

\begin{remark}
The exponent $\kappa$ obtained above need not exceed $n-2$, so the
estimate is \emph{not} a Campanato--H\"older estimate. In particular,
$\mathcal E_a(r)\le Cr^\kappa$ does not exclude spikes whose height
diverges while their Dirichlet energy tends to zero. A finite-index
$\varepsilon$-regularity argument is still essential.
\end{remark}

\section{Interior compactness and propagation}\label{sec:interior-theory}
For an admissible solution stable in $B_r(x)\Subset\Omega$,
Proposition~\ref{i:prop:HZZ} and \eqref{eq:uniform-inputs} give
\begin{equation}\label{i:eq:HZZq}
 \|u\|_{L^\infty(B_{r/2}(x))}
 \le C\bigl(r^{-n/q}+\Lambda Mr^2\bigr).
\end{equation}
Indeed, take $h=\lambda f$, $m=\Lambda M$, and use H\"older's
inequality to bound the averaged $L^1$ norm by
$Cr^{-n/q}\|u\|_{L^q(\Omega)}$.
\begin{remark}
The factor $r^{-n/q}$ diverges as $r\downarrow0$. Thus stable-ball
control does not prohibit peaks shrinking to an unstable point.
This is why the finite-index propagation step is distinct from
the stable regularity theorem.
\end{remark}

\subsection{Removal of an interior puncture}\label{i:sec:puncture}
We now prove that a point is removable for stable solutions whose
reaction is bounded below. Unlike the energy decay of
Theorem~\ref{i:thm:hole}, this uses stability, but it uses neither
monotonicity nor convexity of $f$. The one-dimensional error caused by the negative reaction scales
like $Mr^2$, and its square is summable in the energy iteration.

We need two consequences of stability centered at the puncture. They
are the estimates of \cite[Lemma 2.1]{CFRS}, which is stated for
locally Lipschitz reactions of any sign; the only point is that the
solution is classical only away from the origin. Insert
$\xi=(x\cdot Du)\eta$ in the stability inequality, with $\eta$
supported away from the puncture. Differentiating the equation and
integrating by parts gives
\begin{align*}
0\le\int\bigl\{&(x\cdot Du)^2|D\eta|^2
 +2(x\cdot Du)Du\cdot D(\eta^2)\\
 &-|Du|^2x\cdot D(\eta^2)-(n-2)|Du|^2\eta^2\bigr\}\,dx.
\end{align*}
Take $\eta$ equal to an outer cutoff times an inner cutoff that
vanishes on $B_\vartheta$. The inner errors are bounded by
$C\int_{B_{2\vartheta}}|Du|^2$, which tends to zero because
$u\in H^1$. After scaling this gives
\begin{equation}\label{i:eq:geo-energy}
 \int_{B_r}|Du|^2\le C_n\int_{B_{3r/2}\setminus B_r}|Du|^2.
\end{equation}
For the weighted estimate, multiply the same cutoffs by
$\min\{|x|^{1-n/2},\epsilon^{1-n/2}\}$. First let
$\vartheta\downarrow0$ with $\epsilon>0$ fixed; the inner errors are
now bounded by $C\epsilon^{2-n}\int_{B_{2\vartheta}}|Du|^2\to0$. Then
let $\epsilon\downarrow0$. The coefficient of the radial term is
$(n-2)(10-n)/4>0$, and, after scaling,
\begin{equation}\label{i:eq:geo-radial}
 \mathcal R(r)\le C_nr^{2-n}\int_{B_{3r/2}\setminus B_r}|Du|^2,
 \qquad \mathcal R(r)=\int_{B_r}|x|^{2-n}(\partial_r u)^2\,dx.
\end{equation}
Both estimates are centered at the puncture, and only this center is
used below.

\begin{lemma}[Annular radial Poincar\'e estimate]\label{i:lem:radial-l1}
Let $0<a<b$. There is $C=C(n,a,b)$ such that, for $r>0$ and
$A=B_{br}\setminus\overline{B_{ar}}$, every
$u\in C^2(A)\cap W^{1,1}(A)$ with $-\Delta u\ge-M$ in $A$ satisfies
\begin{equation}\label{i:eq:radial-L1-new}
 \fint_{A}|u-(u)_{A}|\,dx
 \le C\left(r\fint_{A}|\partial_r u|\,dx+Mr^2\right).
\end{equation}
In particular, let $A_r^*=B_{4r}\setminus\overline{B_{r/2}}$. If $u$ is
defined on $B_{4r}\setminus\{0\}$ and
$\mathcal R(t)=\int_{B_t}|x|^{2-n}(\partial_r u)^2\,dx$, then
\begin{equation}\label{i:eq:radial-L1-energy-new}
 \fint_{A_r^*}|u-(u)_{A_r^*}|\,dx
 \le C_n\bigl(\mathcal R(4r)^{1/2}+Mr^2\bigr).
\end{equation}
\end{lemma}
\begin{proof}
By scaling we may take $r=1$. The function
$w=u+M|x|^2/(2n)$ is superharmonic in $A=B_b\setminus\overline{B_a}$,
$|\partial_r w-\partial_r u|\le bM/n$, and the oscillation of
$M|x|^2/(2n)$ on $A$ is at most $b^2M/(2n)$. It therefore suffices to
show that
\begin{equation}\label{i:eq:radial-superharmonic}
 \int_A|w-(w)_A|\le C\int_A|\partial_r w|
\end{equation}
for superharmonic $w\in C^2(A)\cap W^{1,1}(A)$.

We first record an elementary consequence of the fundamental theorem of
calculus along rays. Fix $a<a'<b'<b$ and $A'=B_{b'}\setminus
\overline{B_{a'}}$. For $g\in C^1(A)\cap W^{1,1}(A)$, $\theta\in
S^{n-1}$, and $a<s,t<b$, one has
$|g(t\theta)|\le|g(s\theta)|+\int_a^b|\partial_r g(\rho\theta)|\,d\rho$.
Averaging in $s\in(a',b')$ and integrating in $t$ and $\theta$ give
\begin{equation}\label{i:eq:ray}
 \int_A|g|\le C\int_{A'}|g|+C\int_A|\partial_r g|.
\end{equation}

Suppose \eqref{i:eq:radial-superharmonic} fails. Then there are
superharmonic $w_k$ with $(w_k)_A=0$, $\int_A|w_k|=1$, and
$\varepsilon_k:=\int_A|\partial_r w_k|\to0$. Cover a compact
neighborhood of $\overline{A'}$ in $A$ by finitely many balls whose
doubles lie in $A$. By \cite[Lemma A.1(b1)]{CFRS}, a subsequence
converges in $L^1(A')$. Applying \eqref{i:eq:ray} to $w_k-w_l$, we get
$\int_A|w_k-w_l|\le C\int_{A'}|w_k-w_l|+C(\varepsilon_k+\varepsilon_l)$,
so $w_k\to w$ in $L^1(A)$, with $(w)_A=0$ and $\int_A|w|=1$. The
limit is superharmonic in the sense of distributions, and
$x\cdot Dw=0$ in $\mathcal D'(A)$ because
$\|x\cdot Dw_k\|_{L^1(A)}\le b\varepsilon_k$. Hence
$w(x)=W(x/|x|)$ with $W\in L^1(S^{n-1})$.

Test the superharmonicity of $w$ with $\phi(x)=\chi(|x|)\eta(x/|x|)$,
where $0\le\chi\in C_c^\infty((a,b))$, $\chi\not\equiv0$, and
$0\le\eta\in C^\infty(S^{n-1})$. In polar coordinates
$\Delta\phi=(\chi''+(n-1)\rho^{-1}\chi')\eta+\rho^{-2}\chi\,\Delta_S\eta$,
and $\int_a^b(\chi''+(n-1)\rho^{-1}\chi')\rho^{n-1}\,d\rho
=\int_a^b(\rho^{n-1}\chi')'\,d\rho=0$. Therefore
\[
 0\le-\int_Aw\,\Delta\phi
 =-\int_a^b\chi\rho^{n-3}\,d\rho\int_{S^{n-1}}W\,\Delta_S\eta,
\]
so $\mu=-\Delta_SW$ is a nonnegative measure on the sphere. Its total
mass is $\langle\mu,1\rangle=-\int W\Delta_S1=0$, hence $\mu=0$, $W$ is
harmonic on the closed manifold $S^{n-1}$, and $W$ is constant. Then
$w$ is constant with zero mean, so $w=0$, which contradicts
$\int_A|w|=1$. This proves \eqref{i:eq:radial-L1-new}.

For \eqref{i:eq:radial-L1-energy-new}, use \eqref{i:eq:radial-L1-new}
with $a=1/2$, $b=4$, Cauchy--Schwarz, and $|x|\asymp r$ on $A_r^*$:
\[
 r\fint_{A_r^*}|\partial_r u|
 \le Cr^{1-n/2}\left(\int_{A_r^*}|\partial_r u|^2\right)^{1/2}
 \le C\mathcal R(4r)^{1/2}.
\]
\end{proof}

\begin{lemma}[Inhomogeneous annular rigidity]\label{i:lem:inhom-annular}
Let $3\le n\le9$, $\delta>0$, and $M\ge0$. Let
$u\in H^1(B_2)\cap C^2(B_2\setminus\{0\})$ solve
$-\Delta u=f(u)$, be stable in $B_2\setminus\{0\}$, and satisfy
$f\ge-M$. If
\[
 \int_{B_1}|Du|^2\ge\delta\int_{B_2}|Du|^2,
\]
then, for $A=B_{3/2}\setminus\overline{B_1}$,
\begin{equation}\label{i:eq:annulus-new}
 \int_A|Du|^2\le C_{n,\delta}
 \left(\int_A|x\cdot Du|^2+M^2\right).
\end{equation}
\end{lemma}
\begin{proof}
If the estimate fails, choose a sequence $u_j$, with reactions
$f_j\ge-M$, such that, writing $E_j=\int_A|Du_j|^2>0$,
\[
 \frac{\int_A|x\cdot Du_j|^2+M^2}{E_j}\longrightarrow0.
\]
Set $v_j=(u_j-(u_j)_A)/\sqrt{E_j}$. Thus
$\int_A|Dv_j|^2=1$, $(v_j)_A=0$,
$\|\partial_rv_j\|_{L^2(A)}\to0$, and
$-\Delta v_j\ge-\varepsilon_j$ with
$\varepsilon_j=M/\sqrt{E_j}\to0$.

Estimate \eqref{i:eq:geo-energy} with $r=1$ yields
$\int_{B_1}|Du_j|^2\le C_n E_j$.
By the energy-ratio hypothesis,
$\|Dv_j\|_{L^2(B_2)}\le C_{n,\delta}$.
Poincar\'e's inequality with normalization $(v_j)_A=0$
also gives $\|v_j\|_{H^1(B_2)}\le C_{n,\delta}$.

By Lemma~\ref{i:lem:radial-l1}, used on the fixed annulus $A$,
\[
 \|v_j\|_{L^1(A)}
 \le C_n\bigl(\|\partial_rv_j\|_{L^1(A)}
 +\varepsilon_j\bigr)\longrightarrow0.
\]
First cover the closed annulus $\overline A$ by the half-balls
of finitely many balls whose full balls lie in
$B_2\setminus\{0\}$. The gradient bound in Proposition~\ref{i:prop:HZZ},
the global $H^1$ bound, and $-\Delta v_j\ge-\varepsilon_j$ give
$\|Dv_j\|_{L^{p}(A)}\le C_{n,\delta}$ with $p=p_n>2$.
This bound controls collars up to both artificial boundary spheres
of $A$. On each compact subannulus $A'\Subset A$, use instead
balls contained in $A$. The annular $L^1$ convergence and
Proposition~\ref{i:prop:HZZ} then give $v_j\to0$ uniformly on $A'$.

To upgrade convergence of gradients, put
$\mu_j=-\Delta v_j+\varepsilon_j\ge0$. For any fixed
$A'\Subset A$ and nonnegative cutoff $\psi\in C_c^\infty(A)$
with $\psi=1$ on $A'$, the equation tested against $\psi$
shows that $\int\psi\,d\mu_j$ is bounded. Testing against
$v_j\psi^2$ therefore gives
\[
 \int\psi^2|Dv_j|^2
 =\int v_j\psi^2\,d\mu_j
 -\varepsilon_j\int v_j\psi^2
 -2\int\psi v_j Dv_j\cdot D\psi\longrightarrow0.
\]
The uniform $L^p(A)$ bound, $p>2$, makes the $L^2$ gradient
energy in collars of width $h$ near $\partial A$ at most
$C h^{1-2/p}$. Letting first $j\to\infty$ and then $h\to0$
gives $\int_A|Dv_j|^2\to0$, contradicting its normalization to
one. This proves the lemma.
\end{proof}

\begin{lemma}[Decay of the weighted radial energy]\label{i:lem:radial-decay}
Under the assumptions of Lemma~\ref{i:lem:inhom-annular}, without
its energy-ratio condition, there exist dimensional constants
$\alpha\in(0,1)$ and $C_n$ such that
\begin{equation}\label{i:eq:Rdecay-new}
 \mathcal R(r):=\int_{B_r}|x|^{2-n}(\partial_r u)^2\,dx
 \le C_n\bigl(\|Du\|_{L^2(B_2)}^2+M^2\bigr)r^{2\alpha},
 \qquad 0<r\le1/4.
\end{equation}
\end{lemma}
\begin{proof}
Set $r_j=2^{-j-2}$ and
\[
 a_j=r_j^{2-n}\int_{B_{r_j}}|Du|^2,
 \qquad b_j=\mathcal R(r_j),\qquad j\ge0.
\]
The geometric estimates \eqref{i:eq:geo-energy} and
\eqref{i:eq:geo-radial} imply, for a constant $L=L(n)>1$,
\begin{equation}\label{i:eq:discrete-1-new}
 b_j\le b_{j-1},\qquad a_j+b_j\le La_{j-1}.
\end{equation}
If $a_j\ge a_{j-1}/2$, then
\[
 \frac{\int_{B_{r_j}}|Du|^2}{\int_{B_{2r_j}}|Du|^2}
 \ge 2^{1-n}.
\]
Apply Lemma~\ref{i:lem:inhom-annular} to $U(z)=u(r_jz)$,
with $\delta=2^{1-n}$ and lower reaction bound $Mr_j^2$.
Combining it with \eqref{i:eq:geo-radial} gives
\begin{equation}\label{i:eq:discrete-2-new}
 a_j\ge\tfrac12 a_{j-1}\quad\Longrightarrow\quad
 b_j\le L(b_{j-1}-b_j)+C_nM^2r_j^4.
\end{equation}
Here $L$ has been enlarged if needed.

To remove the inhomogeneous remainder, set
$d_j=M^2r_j^4$, so that $d_{j-1}=16d_j$, and introduce
$\widetilde a_j=a_j+d_j$ and
$\widetilde b_j=b_j+B d_j$, with $B=B(n)$ sufficiently large.
Then $\widetilde b_j\le\widetilde b_{j-1}$ and
$\widetilde a_j+\widetilde b_j\le L'\widetilde a_{j-1}$.
Moreover, $\widetilde a_j\ge\widetilde a_{j-1}/2$ implies
$a_j\ge a_{j-1}/2+7d_j$, so that
\eqref{i:eq:discrete-2-new} applies. With $B$ and $L'$ chosen
so that $15L'B\ge B+C_n$, it gives
\[
 \widetilde b_j\le
 L'(\widetilde b_{j-1}-\widetilde b_j).
\]
The sequences $\widetilde a_j,\widetilde b_j$ therefore satisfy the
hypotheses of \cite[Lemma 3.2]{CFRS} with the constant $L'$. The
initial values are bounded by \eqref{i:eq:geo-radial}, so
$\widetilde a_0+\widetilde b_0\le C_n(\|Du\|_{L^2(B_2)}^2+M^2)$, and that
lemma gives $\theta=\theta(n)\in(0,1)$ with
\[
 b_j\le\widetilde b_j\le C\theta^j
 (\|Du\|_{L^2(B_2)}^2+M^2),\qquad j\ge0.
\]
Monotonicity of $\mathcal R$ interpolates this estimate between
successive dyadic radii, giving \eqref{i:eq:Rdecay-new} with a small
$\alpha>0$ depending only on $n$.
\end{proof}

\begin{theorem}[Punctured stable solutions with signed reactions]
\label{i:thm:puncture-proved}
Let $3\le n\le9$ and
$u\in H^1(B_2)\cap C^2(B_2\setminus\{0\})$ be stable in
$B_2\setminus\{0\}$ and solve
\[
 -\Delta u=f(u),\qquad f\in C^1(\mathbb R),\quad f\ge-M.
\]
Then $u$ has a continuous extension through the origin and, for some
$\alpha=\alpha(n)>0$,
\begin{equation}\label{i:eq:puncture-final}
 \|u\|_{L^\infty(B_1)}
 \le C_n\left(\|u\|_{L^1(B_2)}+\|Du\|_{L^2(B_2)}+M\right),
\end{equation}
and
\begin{equation}\label{i:eq:puncture-modulus}
 |u(x)-u(0)|\le C_n(\|Du\|_{L^2(B_2)}+M)|x|^\alpha
 \qquad (|x|<1/16),
\end{equation}
where the exponent may be reduced to ensure $\alpha<2$.
No monotonicity or convexity of $f$ is needed.
\end{theorem}
\begin{proof}
Put $A_0=\|Du\|_{L^2(B_2)}+M$ and use
Lemma~\ref{i:lem:radial-decay}. For $r<1/16$, set
$A_r^*=B_{4r}\setminus\overline{B_{r/2}}$ and
$c_r=(u)_{A_r^*}$. Lemma~\ref{i:lem:radial-l1} gives
\begin{equation}\label{i:eq:average-decay-new}
 \fint_{A_r^*}|u-c_r|\le C_n(A_0r^\alpha+Mr^2).
\end{equation}
For every $y$ with $r\le|y|\le2r$, the ball
$B_{r/8}(y)$ lies in $A_r^*$, and the reaction for
$u-c_r$ is $s\mapsto f(s+c_r)$, still bounded below by $-M$.
Proposition~\ref{i:prop:HZZ}, applied on these
puncture-free stable balls, and \eqref{i:eq:average-decay-new} yield
\begin{equation}\label{i:eq:shell-pointwise-new}
 \sup_{r\le|y|\le2r}|u(y)-c_r|
 \le C_n(A_0r^\alpha+Mr^2).
\end{equation}
(The balls may be taken slightly smaller to ensure their doubled
radii remain in $A_r^*$.)

Choose $r_j=2^{-j}r_0$ with $r_0=1/32$. A point on the sphere
$|y|=r_j$ belongs to the two successive shells corresponding to
$r_j$ and $r_{j+1}$, so \eqref{i:eq:shell-pointwise-new} implies
\[
 |c_{r_j}-c_{r_{j+1}}|
 \le C_n(A_0r_j^\alpha+Mr_j^2).
\]
The geometric series converges, and therefore $c_{r_j}$ converges
to a number $\ell$ with
$|c_{r_j}-\ell|\le C_n(A_0r_j^\alpha+Mr_j^2)$.
Applying \eqref{i:eq:shell-pointwise-new} on each dyadic shell yields
$|u(y)-\ell|\le C_n(A_0|y|^\alpha+M|y|^2)$ for $|y|<r_0$.
This proves the continuous extension and \eqref{i:eq:puncture-modulus}.

The average $|c_{r_0}|$ is controlled by
$C_n\|u\|_{L^1(B_2)}$ because $r_0$ is fixed. Summation therefore
bounds $|\ell|$ by $C_n(\|u\|_{L^1(B_2)}+A_0)$.
Finally, $B_1\setminus B_{r_0/2}$ has a finite cover by balls compactly
contained in $B_2\setminus\{0\}$. Applying
Proposition~\ref{i:prop:HZZ} on this cover and using
$\|u\|_{L^1(B_2)}+M$ to control the annular data proves
\eqref{i:eq:puncture-final}.
\end{proof}

\begin{remark}
Theorem~\ref{i:thm:puncture-proved} concerns solutions that are
classical outside one point and belong to $H^1$ across it; it says
nothing about general stable weak solutions with nonconvex reactions.
The negative part of the reaction enters only through the remainder
$M^2r^4$ in the discrete iteration.
\end{remark}

\subsection{Finite index compactness and strong local energy convergence}\label{i:sec:compact}
The classical stable estimates first give compactness away from a finite
set. The puncture estimate of Section~\ref{i:sec:puncture} regularizes
the limit, while the quantitative energy modulus gives strong convergence.

\begin{lemma}[Compactness away from finitely many points]\label{i:lem:offpoints}
Let $V\subset\R^n$ be open, $3\le n\le9$. Suppose
$-\Delta v_j=h_j(v_j)$ classically in $V$,
$\ind(v_j,V)\le k$, $h_j\to h$ in $C^1_{\rm loc}(\R)$,
$h_j\ge-L$, and $\{v_j\}$ is bounded in $H^1_{\rm loc}(V)$.
After extraction there are $\Sigma\subset V$, $\#\Sigma\le k$,
and $v$ such that
\[
 v_j\rightharpoonup v\text{ in }H^1_{\rm loc}(V),\qquad
 v_j\to v\text{ in }C^2_{\rm loc}(V\setminus\Sigma).
\]
The limit solves $-\Delta v=h(v)$ off $\Sigma$, has index at most $k$
on $V\setminus\Sigma$, and belongs to $C^2(V)$.
\end{lemma}
\begin{proof}
Extract a diagonal subsequence on a countable basis of balls compactly
contained in $V$, so that stability or instability eventually holds
on each ball. Let $\Sigma$ consist of points with no eventually stable
neighborhood. There cannot be $k+1$ distinct such points: choose disjoint
small balls around them and one negative direction in each ball.
Their span would have negative index $k+1$.

Away from $\Sigma$, Proposition~\ref{i:prop:HZZ}, the local $H^1$ bound,
and $h_j^-\le L$ give uniform local $L^\infty$ and H\"older estimates.
Bounds for $h_j,h_j'$ on the attained range then give local
$C^{2,\beta}$ estimates. One can first use local $W^{2,p}$ estimates
and then differentiate the equation to obtain $W^{3,p}$ estimates.
A diagonal subsequence converges in $C^2$ off $\Sigma$.
The equation and the index bound pass to the limit on compact
subsets of $V\setminus\Sigma$.

Near each $a\in\Sigma$, the limit is stable in a sufficiently small
punctured ball. Otherwise successively choose negative test functions
with disjoint supports in annuli shrinking to $a$, contrary to finite
index. Theorem~\ref{i:thm:puncture-proved} applies to this punctured ball.
It gives a continuous extension of $v$ through $a$.
The extended $h(v)$ is bounded locally, and a point has zero $H^1$
capacity, so the equation extends distributionally. Elliptic regularity
then gives $v\in C^2(V)$.
\end{proof}

\begin{corollary}[Strong local convergence]\label{i:cor:strong}
For every sequence satisfying \eqref{i:eq:PDE}--\eqref{i:eq:super} with
$\ind(u_j,\Omega)\le k$ and \eqref{eq:uniform-inputs} uniformly,
a subsequence has a limit
$u_\infty\in C^2(\Omega)$ such that
\begin{gather*}
 u_j\to u_\infty\text{ strongly in }H^1_{\rm loc}(\Omega),\\
 u_j\to u_\infty\text{ in }C^2_{\rm loc}(\Omega\setminus\Sigma),
 \qquad \#\Sigma\le k.
\end{gather*}
\end{corollary}
\begin{proof}
Extract $f_j\to f_\infty$ and $\lambda_j\to\lambda_\infty$, and apply
Lemma~\ref{i:lem:offpoints} to $h_j=\lambda_jf_j$ using
the energy bound in \eqref{eq:uniform-inputs}. On a fixed compact set remove balls of radius
$\rho$ around $\Sigma$. The gradients converge uniformly on the
remainder. Theorem~\ref{i:thm:hole} bounds the energy on the removed
balls by $Ck\rho^\kappa$, uniformly in $j$; weak lower semicontinuity
gives the same bound for the limit. Let $\rho\downarrow0$ to obtain
strong local gradient convergence. Rellich compactness handles $L^2$.
\end{proof}

\subsection{Interior scale propagation}\label{i:sec:epsilon}
The next result excludes interior spikes of vanishing unscaled energy
once a Morrey bound has been initialized on a finite interval of scales.
It is the signed counterpart of \cite[Proposition 2.7]{FZ}.
A bounded additive error in shifted coercivity is sufficient.

\begin{lemma}[Coercivity after a bounded value shift]\label{i:lem:shift}
Let $\cH\subset C^1(\R)$ be compact for $C^1_{\rm loc}$.
Suppose each $h\in\cH$ satisfies $h'\ge0$, $h(0)\ge0$, and
$th(t)\ge qH(t)$ for $t\ge t_0$, where
$H(t)=\int_0^t h(s)\ud s$ and $q>2^*=2n/(n-2)$.
For every $\mathsf D,A<\infty$ and $2^*<q_0<q$ there is $C_{\mathsf D,A}$
such that
\begin{equation}\label{i:shiftineq}
 (t-c)h(t)\ge q_0\bigl(H(t)-H(c)\bigr)-C_{\mathsf D,A}
 \quad(t\ge-\mathsf D,\ |c|\le A,\ h\in\cH).
\end{equation}
\end{lemma}
\begin{proof}
For $t$ sufficiently large depending on $A,t_0,q,q_0$,
$t-c\ge(q_0/q)t$. Since $h(t)\ge0$ for $t\ge0$,
$(t-c)h(t)\ge q_0H(t)$.
The values $H(c)$ are uniformly bounded.
The remaining $t$ lie in a fixed bounded interval, where compactness
bounds all terms in \eqref{i:shiftineq}.
\end{proof}

\begin{theorem}[Interior scale propagation]\label{i:thm:epsilon}
Let $3\le n\le9$, and let $\cH$ satisfy Lemma~\ref{i:lem:shift}
and the uniform lower bound $h\ge-L$ on $\R$.
Fix $\mathsf D,A<\infty$, $k\ge0$, and $0<\gamma<1$.
There is an integer $m_0$, depending only on these data and
$n,\cH,q,t_0,\gamma$, with the following property.
Suppose $u\in C^2(B_1)$ satisfies
\[
 -\Delta u=h(u),\quad h\in\cH,\quad u\ge-\mathsf D,\quad
 \int_{B_1}|u|\dd\le A,\quad \ind(u,B_1)\le k.
\]
Put $d=n-2+2\gamma$. If
\begin{equation}\label{i:initial}
 \int_{B_r}|Du|^2\dd\le r^d
 \qquad(2^{-m_0}\le r\le1),
\end{equation}
then the same inequality holds for every $0<r\le1$, and
\begin{equation}\label{i:pointbound}
 |u(0)|\le C_n A+C_{n,\gamma}.
\end{equation}
\end{theorem}
\begin{proof}
It suffices to prove, for every $m\ge m_0$, the implication from
the energy bound on $[2^{-m},1]$ to the bound on $[2^{-m-1},1]$.
If there is no such $m_0$, choose $m_j\to\infty$, solutions $u_j$,
and $h_j\in\cH$ such that
\begin{equation}\label{i:goodscales}
 \int_{B_r}|Du_j|^2\dd\le r^d\quad(2^{-m_j}\le r\le1),
\end{equation}
but the bound fails at some $s_j\in[2^{-m_j-1},2^{-m_j}]$.
Let $r_j=2^{-m_j}$ and $A_s=B_s\setminus\overline{B_{s/2}}$.

\emph{Step 1: bounded centering values and normalization.}
Annular Poincar\'e and \eqref{i:goodscales} give, at successive
dyadic radii $s,2s$ with $r_j\le s$ and $2s\le1$,
\[
 |(u_j)_{A_s}-(u_j)_{A_{2s}}|
 \le C_ns^{1-n/2}\|Du_j\|_{L^2(B_{2s})}
 \le C_{n,\gamma}s^\gamma.
\]
Summing from the outer annulus down to $A_{2r_j}$ and using
the $L^1$ bound shows that
\[
 |c_j|\le C_nA+C_{n,\gamma},\qquad
 c_j=(u_j)_{A_{2r_j}}.
\]
Define
\begin{equation}\label{i:normalization}
 w_j(x)=r_j^{-\gamma}\bigl(u_j(r_jx)-c_j\bigr),\qquad
 \widetilde h_j(t)=r_j^{2-\gamma}h_j(c_j+r_j^\gamma t).
\end{equation}
Then $-\Delta w_j=\widetilde h_j(w_j)$ on $B_{1/r_j}$,
$(w_j)_{A_2}=0$, and its index is at most $k$.
Compactness of $\cH$ and boundedness of $c_j$ imply
\begin{equation}\label{i:normalized-small}
 \widetilde h_j\to0\text{ in }C^1_{\rm loc}(\R),\qquad
 \widetilde h_j\ge-Lr_j^{2-\gamma}.
\end{equation}
For every fixed $R\ge1$ and all large $j$, scaling gives
\begin{equation}\label{i:normalized-energy}
 \int_{B_R}|Dw_j|^2\dd\le R^d,\qquad
 \int_{B_1}|Dw_j|^2\dd>2^{-d}.
\end{equation}
The second inequality follows because $s_j\ge r_j/2$ is a
failure radius. Poincar\'e with the fixed annular normalization
also bounds $w_j$ in $H^1(B_R)$ for every fixed $R$.

\emph{Step 2: the normalized weak limit is zero.}
The stable-neighborhood construction in Lemma~\ref{i:lem:offpoints}
and a diagonal extraction give $\Sigma\subset\R^n$, $\#\Sigma\le k$,
and
\[
 w_j\rightharpoonup w\text{ in }H^1_{\rm loc}(\R^n),\qquad
 w_j\to w\text{ in }C^2_{\rm loc}(\R^n\setminus\Sigma).
\]
The normalized reactions are uniformly bounded below, as required
for Proposition~\ref{i:prop:HZZ}.
In this step a nonlinear puncture theorem is unnecessary:
\eqref{i:normalized-small} implies $\Delta w=0$ off $\Sigma$,
and the zero $H^1$ capacity of finite sets extends this equation
to all of $\R^n$.

The limit satisfies $(w)_{A_2}=0$ and
$\int_{B_R}|Dw|^2\le R^d$ for $R\ge1$.
For each fixed $x$, the mean-value inequality for harmonic
derivatives gives
\[
 |Dw(x)|^2\le C_nR^{-n}\int_{B_R(x)}|Dw|^2\dd
 \le C_{n,\gamma}R^{-2+2\gamma}\longrightarrow0.
\]
Thus $w$ is constant; its annular average gives $w=0$.

\emph{Step 3: energy and Pohozaev identities on a good annulus.}
One of the $k+1$ disjoint annuli
$B_{i+1}\setminus\overline{B_i}$, $1\le i\le k+1$,
contains no point of $\Sigma$. Choose a radial
$\phi\in C_c^\infty(B_{i+1})$, $0\le\phi\le1$,
equal to one on $B_{i+1/4}$, with its derivatives supported
inside this annulus. On their support $w_j\to0$ in $C^2$.
Write
\[
 U_j=c_j+r_j^\gamma w_j,\quad
 K_j=r_j^{2-2\gamma}\bigl(H_j(U_j)-H_j(c_j)\bigr),\quad
 H_j(t)=\int_0^t h_j(s)\ud s,\quad
 I_j=\int\phi|Dw_j|^2\dd.
\]
The equation tested against $w_j\phi$ gives
\begin{equation}\label{i:energy-normal}
 I_j=\int\phi\,\widetilde h_j(w_j)w_j\dd+o(1).
\end{equation}
The test $(x\cdot Dw_j)\phi$, or the localized Pohozaev vector
field, gives
\begin{equation}\label{i:pohoz-normal}
 n\int\phi K_j\dd=\frac{n-2}{2}I_j+o(1).
\end{equation}
All gradient errors are supported where $w_j\to0$ in $C^2$.
The potential errors vanish as well: on that support,
$|K_j|\le Cr_j^{2-\gamma}|w_j|\to0$ since $c_j$ and $U_j$
stay in a fixed bounded interval. The cutoff is compactly
supported in the normalized interior domain for all large $j$;
there is no physical boundary term.

\emph{Step 4: the strict supercritical gap gives a contradiction.}
Choose $2^*<q_0<q$. Since $U_j=u_j(r_j\,\cdot)\ge-\mathsf D$,
Lemma~\ref{i:lem:shift} yields
\[
 \widetilde h_j(w_j)w_j
 =r_j^{2-2\gamma}(U_j-c_j)h_j(U_j)
 \ge q_0K_j-Cr_j^{2-2\gamma}.
\]
Combining \eqref{i:energy-normal} and \eqref{i:pohoz-normal}, we obtain
\[
 \left(q_0\frac{n-2}{2n}-1\right)I_j
 \le Cr_j^{2-2\gamma}+o(1)\longrightarrow0.
\]
The coefficient is positive and $I_j>2^{-d}$ by
\eqref{i:normalized-energy}. This contradiction proves the one-step
implication, hence the energy bound at all scales.

Finally sum the annular Poincar\'e estimates down to zero.
Since $u$ is classical at zero, this gives
$|u(0)-(u)_{A_1}|\le C_{n,\gamma}\sum_{\ell\ge0}2^{-\ell\gamma}
\le C_{n,\gamma}$.
The $L^1$ bound on $A_1$ proves \eqref{i:pointbound}.
\end{proof}

\begin{remark}[The two different signed errors]
The lower reaction bound after normalization has size
$Lr_j^{2-\gamma}$. The bounded error in shifted coercivity has
size $Cr_j^{2-2\gamma}$ in the energy--Pohozaev comparison.
Both vanish when $0<\gamma<1$.
The lemma does not assert that small unscaled $H^1$ energy alone
implies boundedness; it uses an initial Morrey bound over a
finite interval of scales.
\end{remark}

\subsection{Initialization and the uniform interior theorem}\label{i:sec:interior-proof}
We now initialize Theorem~\ref{i:thm:epsilon} using the regular limit
and strong local energy convergence. This gives the following interior
part of Theorem~\ref{thm:energy-compactness}.
\begin{theorem}[Uniform interior bound]\label{i:thm:interior}
Fix $\Omega'\Subset\Omega$. All admissible solutions satisfying
\eqref{eq:uniform-inputs} obey
\[
 \|u\|_{L^\infty(\Omega')}\le C_{\Omega'}.
\]
\end{theorem}

\begin{proof}[Proof of Theorem~\ref{i:thm:interior}]
If the bound fails, \eqref{eq:uniform-inputs} and
Corollary~\ref{i:cor:strong} give a sequence $u_j$,
$u_\infty\in C^2(\Omega)$, and $x_j\in\Omega'$ such that
$u_j(x_j)\to\infty$. After extraction
$x_j\to x_*\in\overline{\Omega'}\subset\Omega$, and the convergence
is strong in $H^1$ on a fixed neighborhood of $x_*$.

Fix $\gamma\in(0,1)$ and $d=n-2+2\gamma$.
Choose a fixed small $R>0$ with $B_{3R}(x_*)\Subset\Omega$ and
\[
 C_nR^2\|Du_\infty\|_{L^\infty(B_{3R}(x_*))}^2\le\tfrac14.
\]
Set
\[
 v_j(y)=u_j(x_j+Ry),\qquad
 \cH_R=\{R^2\lambda f:\ f\in\cK,\ 0\le\lambda\le\Lambda\}.
\]
This is a compact family in $C^1_{\rm loc}$, with nondecreasing
members, $h(0)\ge0$, a uniform lower bound, and the same
supercritical $q,t_0$. The lower bound $v_j\ge-\mathsf D$ persists.
Strong local $L^1$ convergence gives $\int_{B_1}|v_j|\le A$
for some fixed $A$.
For $v_\infty(y)=u_\infty(x_*+Ry)$, the choice of $R$ gives
$\int_{B_s}|Dv_\infty|^2\le\tfrac14s^n\le\tfrac14s^d$
for $0<s\le1$.
Choose $m_0$ for the now fixed data
$\cH_R,\mathsf D,A,k,\gamma$, and put $s_0=2^{-m_0}$.
The translations $x_j\to x_*$ and strong local $H^1$ convergence
imply $v_j\to v_\infty$ strongly in $H^1(B_1)$.
For all sufficiently large $j$, simultaneously for $s_0\le s\le1$,
\begin{align*}
 \int_{B_s}|Dv_j|^2
 &\le2\int_{B_s}|Dv_\infty|^2
     +2\|Dv_j-Dv_\infty\|_{L^2(B_1)}^2\\
 &\le\tfrac12s^d+\tfrac12s_0^d\le s^d.
\end{align*}
Theorem~\ref{i:thm:epsilon} therefore bounds
$|v_j(0)|=|u_j(x_j)|$ uniformly, a contradiction.
\end{proof}

\begin{remark}[Order of choices]
First fix $R$ using the smooth limit, then choose $m_0$ for
$\cH_R$, and only then take $j$ large. No quantitative
convergence rate, or uniform bound for $m_0$ as $R\downarrow0$,
is required.
\end{remark}

\section{Global compactness at finite Morse index}\label{sec:boundary-flux}
\subsection{A compactness improvement for the original sequence}\label{w:sec:global-compact}
The Whitney estimate upgrades local compactness to compactness on
the entire Dirichlet domain. Theorem~\ref{i:thm:hole} and
Corollary~\ref{i:cor:strong} give
\begin{equation}\label{w:old-modulus}
 \sup_j\int_{\Omega\cap B_r(a)}|Du_j|^2\dd\le Cr^\kappa,
 \quad a\in\overline\Omega,
 \qquad u_j\to u_\infty\text{ strongly in }H^1_{\rm loc}(\Omega),
\end{equation}
for some $\kappa>0$. The first bound follows from the
supercritical $L^q$ estimate and localized Pohozaev hole filling;
the second follows from interior compactness and removal of the
isolated interior points.

\begin{corollary}[Strong global energy convergence]\label{w:cor:global-compact}
For every admissible sequence satisfying \eqref{eq:uniform-inputs}
uniformly, after extraction,
\begin{equation}\label{w:strong-global}
 u_j\longrightarrow u_\infty\quad\text{strongly in }H^1_0(\Omega).
\end{equation}
In particular, no energy concentrates at the boundary.
\end{corollary}
\begin{proof}
The unnormalized flux is uniformly bounded in $L^2(\partial\Omega)$.
Indeed, \eqref{eq:uniform-inputs} bounds $\int|Du_j|^2$,
and Corollary~\ref{i:cor:flux} bounds
$\int_{\partial\Omega}|\partial_\nu u_j|^2\dS$ by $C(A_0+\Lambda)$.
Adding the fixed bounded torsion correction preserves the flux bound.

Proposition~\ref{w:prop:strip} bounds the good-cell energy in a
boundary layer of width $t$ by $Ct$. There are at most $N_nk$
bad cells. If such a cell meets that layer, its side length is at
most $Ct$ and it lies in a ball of radius $Ct$ centered on
$\partial\Omega$. Its energy is at most $Ct^\kappa$ by
\eqref{w:old-modulus}. Consequently, uniformly in $j$,
\begin{equation}\label{w:layer-uniform}
 \int_{\{\dist(x,\partial\Omega)<t\}}|Du_j|^2\dd
 \le C\bigl(t+k t^\kappa\bigr)\longrightarrow0.
\end{equation}
Combine \eqref{w:layer-uniform} with strong convergence on fixed
interior subdomains. Weak lower semicontinuity gives the same small
layer bound for the limit. This proves global gradient convergence;
Poincar\'e's inequality gives the $L^2$ convergence and the zero trace.
\end{proof}

The limit is classical in the interior and inherits the index bound.
More precisely, after extraction,
\begin{equation}\label{c:old-compact}
 u_j\to u\text{ in }H^1_0(\Omega),\quad u\in C^2(\Omega),\quad
 \ind(u,\Omega)\le k,\quad f_j\to f\text{ in }C^1_{\rm loc},\quad
 \lambda_j\to\lambda.
\end{equation}
The uniform interior bound and local elliptic estimates also give
$C^2_{\rm loc}(\Omega)$ convergence after extraction. Thus any finite
family of negative directions for the limit has compact support and
gives the same negative subspace for all sufficiently large $j$.

\subsection{Sources, potentials, and fluxes of the original weak limit}
To analyze a possible boundary singularity of $u$ in
\eqref{c:old-compact}, we first justify the identities inherited by
that limit. We also need integrability and exact energy testing for that limit.

\begin{lemma}[Energy testing for a positive source]\label{lem:positive-source-testing}
Let $g\in L^1(\Omega)$ be nonnegative, and suppose
$v\in H^1_0(\Omega)$ solves $-\Delta v=g$ distributionally.
Then $v\ge0$, $gv\in L^1(\Omega)$, and
\[
 \int_\Omega|Dv|^2=\int_\Omega gv.
\]
If $g_l=\min\{g,l\}$ and $-\Delta v_l=g_l$ with zero boundary
data, then $v_l\uparrow v$ almost everywhere and
$v_l\to v$ strongly in $H^1_0(\Omega)$. For every
$\chi\in C^\infty(\overline\Omega)$, the localized energy test
is valid:
\[
 \int\chi^2|Dv|^2+2\int\chi vDv\cdot D\chi
 =\int\chi^2gv.
\]
\end{lemma}
\begin{proof}
Since $g=-\Delta v\in H^{-1}(\Omega)$, its positivity on
nonnegative smooth tests extends to the positive cone of
$H^1_0(\Omega)$ by nonnegative approximation. The weak comparison
principle gives $0\le v_l\le v_{l+1}\le v$.
Each $v_l$ belongs to $W^{2,p}(\Omega)$ for every finite $p$,
and in particular is bounded, is $C^1$ up to the boundary, and
has zero boundary value.

For fixed $l$, we justify the equality
$\langle g,v_l\rangle=\int gv_l$. Cut off $v_l$ in a boundary
layer of width $\eta$. The bound
$|v_l(x)|\le C_l\dist(x,\partial\Omega)$ makes the cutoff error
tend to zero in $H^1$, while the suprema remain bounded.
Interior mollification then gives
$\phi_{l,m}\in C_c^\infty(\Omega)$ converging to $v_l$ in
$H^1_0$ and almost everywhere, with a bound in $L^\infty$
independent of $m$. Continuity of the $H^{-1}$ pairing and
dominated convergence against $g\in L^1$ prove the equality.
Consequently
\[
 \|Dv_l\|_2^2=\int g_lv_l\le\int gv_l
 =\int Dv\cdot Dv_l\le\|Dv\|_2\|Dv_l\|_2.
\]
Thus the sequence is bounded in $H^1_0$. Every weak limit
solves $-\Delta v=g$, since $g_l\to g$ in $L^1$, and uniqueness
identifies it with $v$. Monotonicity therefore gives
$v_l\uparrow v$ almost everywhere.
The products $g_lv_l$ increase to $gv$, so monotone convergence
and weak lower semicontinuity yield
\[
 \int gv=\lim_l\|Dv_l\|_2^2
 \le\|Dv\|_2^2\le\liminf_l\|Dv_l\|_2^2.
\]
The equality of energies proves $gv\in L^1$ and strong
$H^1_0$ convergence. Finally, test the bounded-source equation
by $v_l\chi^2$. Strong convergence passes the gradient terms,
and $g_lv_l\chi^2\to gv\chi^2$ in $L^1$ by domination.
This proves the localized identity.
\end{proof}

\begin{lemma}[Strong convergence of the sources and potentials]\label{c:lem:pot-original}
For a sequence as in \eqref{c:old-compact},
\begin{align}
 \lambda_j f_j(u_j)&\to\lambda f(u)&&\text{in }L^1(\Omega),
 \label{c:source-strong}\\
 \lambda_j u_jf_j(u_j)&\to\lambda uf(u)&&\text{in }L^1(\Omega),
 \label{c:energy-source-strong}\\
 \lambda_jF_j(u_j)&\to\lambda F(u)&&\text{in }L^1(\Omega).
 \label{c:potential-strong}
\end{align}
The limit satisfies $-\Delta u=\lambda f(u)$ in $\Omega$ and
$\int|Du|^2=\lambda\int uf(u)$.
\end{lemma}
\begin{proof}
All reactions and primitives are bounded uniformly on $[-\mathsf D,t_0]$.
For attained values $t\ge-\mathsf D$,
\begin{equation}\label{c:coercive-original}
 tf_j(t)\ge-C,\quad F_j(t)\ge-C,\quad
 |F_j(t)|\le q^{-1}tf_j(t)+C.
\end{equation}
The energy test gives a uniform $L^1$ bound for
$\lambda_j|u_jf_j(u_j)|$. On $\{u_j>T\}$, $T>\max\{1,t_0\}$,
\[
 \lambda_j|f_j(u_j)|\le T^{-1}\lambda_j u_jf_j(u_j).
\]
The integral of this tail is at most $C/T$; on the bounded value
range the sources are uniformly bounded. Thus the sources are uniformly
integrable and converge in $L^1$ by almost everywhere convergence.
Their distributional limit is $-\Delta u$.

The nonnegative lift $v=u+\lambda M\tau\in H^1_0(\Omega)$ solves
$-\Delta v=g:=\lambda(f(u)+M)\ge0$, with $g\in L^1$.
Lemma~\ref{lem:positive-source-testing} gives $gv\in L^1$,
the exact energy equality, and localized energy testing.
Expanding $(v-\lambda M\tau)(g-\lambda M)$ shows that
$\lambda uf(u)\in L^1$.
Test the torsion equation by $v\chi^2$ and the lift equation
by the bounded function $\lambda M\tau\chi^2$, justified by
the bounded approximation in that lemma. Subtracting the
torsion terms gives
\[
 \int\chi^2|Du|^2+2\int\chi uDu\cdot D\chi
 =\lambda\int\chi^2uf(u).
\]
In particular $\int|Du|^2=\lambda\int uf(u)$.
For $\lambda>0$ this also gives $uf(u)\in L^1$;
for $\lambda=0$, the zero-Dirichlet harmonic solution is zero.
The nonnegative functions $\lambda_j u_jf_j(u_j)+C$ have almost
everywhere limits and convergent integrals, by \eqref{c:old-compact}
and this identity. Scheff\'e's lemma proves
\eqref{c:energy-source-strong}. Finally \eqref{c:coercive-original}
gives uniform integrability of the potentials; their pointwise
convergence proves \eqref{c:potential-strong}.
\end{proof}

\begin{lemma}[Green representation and a limiting Rellich inequality]
\label{c:lem:limit-flux}
The positive lift $v=u+\lambda M\tau$ is the Green potential of
$g=\lambda(f(u)+M)$. Its Poisson flux
\[
 p(s)=\int_\Omega P_\Omega(s,y)g(y)\,\mathrm{d}y
\]
belongs to $L^2(\partial\Omega)$ and is the weak $L^2$ limit of the
fluxes of $v_j=u_j+\lambda_jM\tau$. Put
$u_\nu=-p-\lambda M\partial_\nu\tau$.
For every smooth vector field $X=\eta e$ supported in a boundary
chart, with $\eta\ge0$ and $e\cdot\nu>0$ there,
\begin{align}\label{c:rellich-limit}
 \frac12\int_{\partial\Omega}(X\cdot\nu)u_\nu^2\dS
 \le \int_\Omega\left[
 Du\cdot DX\,Du-\tfrac12(\operatorname{div}X)|Du|^2
       +\lambda F(u)\operatorname{div}X\right]\dd.
\end{align}
Consequently the local flux bound proved below is also valid for
rescalings of $u$, provided their local energies and scaled potential
errors are bounded.
\end{lemma}
\begin{proof}
The Green representation follows from the positive $H^1_0$ solution
of $-\Delta v=g$ by truncation and uniqueness. The original fluxes
are bounded in $L^2$ by Corollary~\ref{i:cor:flux}. For any continuous
boundary function $\psi$, their pairing with $\psi$ is the integral
of $g_j$ against the bounded harmonic extension of $\psi$.
The strong source convergence proves that their weak limit is exactly
the displayed Poisson flux of $g$. This also identifies the normal
trace of $u$.
For $u_j$ the Rellich identity is an equality. Strong gradient
convergence and \eqref{c:potential-strong} pass its bulk side to the
limit. Weighted weak lower semicontinuity on the boundary gives
\eqref{c:rellich-limit}.
On a small boundary ball, take $e$ to be the outward normal at
its center and a cutoff $\eta$ equal to one on the smaller ball.
The left side controls the squared normal trace. On the right, the
derivatives of $X$ have size $C/r$, so it is bounded by the energy
and potential in the larger ball divided by $r$. Testing the equation
by $u\chi^2$ and using \eqref{c:coercive-original} bounds the potential
there by the energy, a scaled $L^2$ term, and the bounded coercivity
error, as in Lemma~\ref{w:lem:rellich} below.
\end{proof}

\begin{lemma}[Normalized data for the original weak limit]
\label{lem:weak-normalized-availability}
Let $u$ be the limit in \eqref{c:old-compact}, with reaction
$\lambda f\ge-\lambda M$. On any rescaled stable cap, the conclusions
of Lemma~\ref{lem:normalized-availability} hold for normalizations
of $u$ satisfying \eqref{c:sizes-general}. No regularity at the
boundary center is needed for this assertion.
If $u$ is $C^1$ up to the physical boundary on a stable cap,
the estimate \eqref{c:stable-cap} holds there as well.
\end{lemma}
\begin{proof}
The pointwise calculations of
Lemma~\ref{lem:normalized-availability} use only monotonicity and the
lower reaction bound, and apply to the attained values of $u$.
Lemma~\ref{c:lem:pot-original} supplies the nonnegative torsion lift
and the exact localized energy test. Lemma~\ref{c:lem:limit-flux}
supplies the global Green representation and the local Rellich
inequality. Their rescalings give every condition in
Definition~\ref{def:normalized-data}, including the bounds for the
torsion correction and its normal derivative.

If $u$ is $C^1$ on the cap, the maximum over radii in the proof of
Theorem~\ref{c:thm:stable-cap} is attained as before.
The preceding availability, strong stable compactness, and the
geometric inequality give exactly the same blow-up contradiction.
The bound $K\le\Lambda M+\Lambda\max_{\mathcal K}f(0)$ gives
\eqref{c:stable-cap}. Thus this use for the weak limit follows
from the proved energy and flux identities, rather than from an
approximation theorem.
\end{proof}

\section{Boundary propagation at sublinear amplitude}\label{sec:sublinear-boundary}
\subsection{Normalization and the local flux bound}
We first treat the normalizations whose reactions converge locally in
$C^1$. No boundary stable regularity is assumed in this step.
For $a\in\partial\Omega$, let $O_a$ take $e_n$ to the inward unit
normal. Given $a_j\in\partial\Omega$ and $\rho_j\downarrow0$, put
\begin{equation}\label{w:norm}
 \Omega_j=\rho_j^{-1}O_{a_j}^{-1}(\Omega-a_j),\qquad
 U_j(x)=\rho_j^{-\gamma}u_j(a_j+\rho_jO_{a_j}x),\quad 0<\gamma<1.
\end{equation}
The domains converge locally to the half-space in $C^2$.
The positive lift is $U_j+\rho_j^{-\gamma}\lambda_jM
\tau(a_j+\rho_jO_{a_j}x)$.

\begin{theorem}[No energy defect under sublinear normalization]\label{w:thm:norm}
Let $d=n-2+2\gamma$. Suppose, for every fixed $R\ge1$ and all
sufficiently large $j$,
\begin{equation}\label{w:growth}
 \int_{\Omega_j\cap B_R}|DU_j|^2\dd\le C_0R^d,
\end{equation}
with $C_0$ independent of $j,R$. Then, for every finite $R$,
\begin{equation}\label{w:vanish}
 \int_{\Omega_j\cap B_R}|DU_j|^2\dd\longrightarrow0.
\end{equation}
\end{theorem}
We establish the local flux bound before proving the theorem.

Write $\lambda_j,f_j,F_j$ for the data of $u_j$ and set
\begin{align}
 h_j(t)&=\rho_j^{2-\gamma}\lambda_j f_j(\rho_j^\gamma t),&
 K_j(t)&=\rho_j^{2-2\gamma}\lambda_j F_j(\rho_j^\gamma t),
 \label{w:scaled-reactions}\\
 \varepsilon_j&=\rho_j^{2-2\gamma},&
 m_j&=\rho_j^{2-\gamma}\lambda_j M.
 \nonumber
\end{align}
Thus $K_j'=h_j$, $K_j(0)=0$, and
\begin{equation}\label{w:small-reactions}
 h_j\longrightarrow0\text{ in }C^1_{\rm loc}(\R),\qquad
 h_j\ge-m_j,\qquad m_j\to0.
\end{equation}
Uniform compactness of the original family and the range
$u_j\ge-\mathsf D$ imply, along the attained values $t=U_j(x)$,
\begin{equation}\label{w:scaled-coercivity}
 th_j(t)\ge-C\varepsilon_j,\quad
 K_j(t)\ge-C\varepsilon_j,\quad
 |K_j(t)|\le q^{-1}th_j(t)+C\varepsilon_j.
\end{equation}
For $\rho_j^\gamma t\ge t_0$ these follow from \eqref{i:eq:super};
on $[-\mathsf D,t_0]$ all original expressions are uniformly bounded.

\begin{lemma}[Local Rellich bound]\label{w:lem:rellich}
Under \eqref{w:growth}, for every fixed $R$,
\begin{equation}\label{w:local-flux}
 \int_{\partial\Omega_j\cap B_R}|\partial_\nu U_j|^2\dS\le C_R,
 \qquad
 \int_{\Omega_j\cap B_R}|K_j(U_j)|\dd\le C_R.
\end{equation}
\end{lemma}
\begin{proof}
The zero extensions of $U_j$ have uniformly bounded $H^1(B_{8R})$
norms. Indeed, a fixed fraction of this ball lies outside $\Omega_j$
for large $j$, so Poincar\'e with this zero set and \eqref{w:growth}
control the $L^2$ norm. Test the equation with $U_j\chi^2$, for
a cutoff equal to one on $B_{4R}$ and supported in $B_{8R}$.
The last inequality of \eqref{w:scaled-coercivity} gives
\[
 \int_{\Omega_j\cap B_{4R}}|K_j(U_j)|\dd
 \le C_R\int_{\Omega_j\cap B_{8R}}(|DU_j|^2+U_j^2)\dd
       +C_R\varepsilon_j\le C_R.
\]
For the boundary estimate use the Rellich vector field $X=\eta e$
with $\eta\ge0$, $\eta=1$ on $B_R$, supported in $B_{2R}$,
and $e=-e_n$. Since the scaled boundary converges to $\{x_n=0\}$,
$e\cdot\nu_j\ge1/2$ on the physical boundary in this ball for
large $j$. The divergence identity is
\[
 \operatorname{div}\left[(X\cdot DU_j)DU_j
       -\tfrac12|DU_j|^2X+K_j(U_j)X\right]
 =DU_j\cdot DX\,DU_j
       -\tfrac12(\operatorname{div}X)|DU_j|^2
       +(\operatorname{div}X)K_j(U_j).
\]
On $\partial\Omega_j$, $U_j=0$, its tangential derivatives vanish,
and $K_j(0)=0$. Hence the boundary integrand is
$\tfrac12(X\cdot\nu_j)(\partial_\nu U_j)^2$.
Integration bounds the flux on $B_R$ by
$C_R\int_{B_{2R}\cap\Omega_j}(|DU_j|^2+|K_j(U_j)|)$.
This proves \eqref{w:local-flux}.
\end{proof}

The positive Green lift also survives this normalization. Namely,
\begin{align}
 Z_j(x)&=\rho_j^{-\gamma}\lambda_jM
                 \tau(a_j+\rho_j O_{a_j}x),& V_j&=U_j+Z_j,\label{w:scaled-lift}\\
 0\le Z_j(x)&\le b_j\dist(x,\partial\Omega_j),&
 b_j&\le C\rho_j^{1-\gamma}\longrightarrow0.
 \nonumber
\end{align}
It follows that $V_j\ge0$, $-\Delta V_j=h_j(U_j)+m_j\ge0$,
and $p_j=-\partial_\nu V_j\ge0$ on the full scaled boundary.
The derivative of $Z_j$ is bounded by $b_j$ there, so
Lemma~\ref{w:lem:rellich} yields
\begin{equation}\label{w:positive-flux}
 \|p_j\|_{L^2(\partial\Omega_j\cap B_R)}\le C_R.
\end{equation}
This is a local bound. Scaling the original global flux estimate
alone would not give it in dimensions greater than two.

\begin{proof}[Proof of Theorem~\ref{w:thm:norm}]
\emph{Step 1: the weak limit is zero.}
The zero extensions are bounded in $H^1$ on each fixed ball.
After a diagonal extraction they converge weakly in that space and
strongly in local $L^2$ to a function $U$ vanishing on the lower
half-space. In particular, its trace on $\{x_n=0\}$ is zero.
The usual disjoint-negative-directions argument gives a set
$\Sigma\subset\R^n_+$, $\#\Sigma\le k$, outside which the
sequence has eventually stable interior neighborhoods. Applying
Proposition~\ref{i:prop:HZZ} on these neighborhoods and then using
\eqref{w:small-reactions} gives $U_j\to U$ in $C^2$ on compact
subsets of $\R^n_+\setminus\Sigma$. Thus $\Delta U=0$ there.
Finite sets have zero $H^1$ capacity for $n\ge3$, so $U$ is
harmonic in the whole half-space. Its odd reflection is a weak
harmonic function on $\R^n$. The zero trace justifies the reflection;
it can also be obtained by approximation with test functions vanishing
near the plane. The growth bound passes to the reflected function:
\[
 \int_{B_R}|DU^{\rm odd}|^2\dd\le C R^d\qquad(R\ge1).
\]
The mean-value inequality for harmonic derivatives gives, for fixed $x$,
\[
 |DU^{\rm odd}(x)|^2\le C_xR^{-n}
              \int_{B_{2R}}|DU^{\rm odd}|^2\dd
 \le C_xR^{-2+2\gamma}\longrightarrow0.
\]
Consequently $U=0$, including its constant part by the zero trace.

\emph{Step 2: the defect measure has finite support.}
On a subsequence let
$|DU_j|^2\mathbf1_{\Omega_j}\,\mathrm{d}x\rightharpoonup\mu$
locally as nonnegative measures on $\R^n$.
In the open half-space, $\mu$ is supported in $\Sigma$.
For each $j$, Lemma~\ref{w:lem:bad} leaves at most $N_nk$ bad
Whitney cells in the entire domain. Extract limits of their centers
and sizes, allowing limits at infinity. Cells of size bounded below
stay a positive distance from the boundary. All boundary limits of
cells whose sizes tend to zero therefore form a set
$S_\partial\subset\{x_n=0\}$ with $\#S_\partial\le N_nk$.

On any compact boundary patch disjoint from $S_\partial$, sufficiently
thin layers contain no bad cell for all sufficiently large $j$.
Proposition~\ref{w:prop:strip}, \eqref{w:positive-flux}, and $b_j,m_j\to0$
bound the energy in their good cells by $C_Rt$.
First let $j\to\infty$, then $t\downarrow0$.
There is no boundary mass on this patch. Hence
\begin{equation}\label{w:atomic-support}
 \operatorname{supp}\mu\subset\Sigma\cup S_\partial,
\end{equation}
a finite set. In particular $\mu$ is a sum of atoms.

\emph{Step 3: the Pohozaev gap excludes each atom.}
Fix $z\in\Sigma\cup S_\partial$ and a small ball around $z$
containing no other point of this set. If $z$ is interior, take
$z_j=z$ for large $j$; if $z$ lies on the plane, choose
$z_j\in\partial\Omega_j$ with $z_j\to z$. Take a smooth radial
cutoff $\phi_j$ centered at $z_j$, equal to one near $z_j$,
whose gradient is supported in a fixed annular neighborhood of $z$
disjoint from \eqref{w:atomic-support}. The energy on this annulus
tends to zero. Since $U_j\to0$ strongly in local $L^2$,
all mixed cutoff terms tend to zero as well.
Moreover, using an auxiliary cutoff in the same annulus, testing by
$U_j\psi^2$ and using \eqref{w:scaled-coercivity} gives
\begin{equation}\label{w:shell-potential}
 \int_{\operatorname{supp}D\phi_j}|K_j(U_j)|\dd\longrightarrow0.
\end{equation}
The auxiliary cutoff can be chosen equal to one on the support in
\eqref{w:shell-potential} and supported in a slightly wider defect-free
annulus; this controls the whole annular potential, not just a subannulus.

Set $I_j=\int_{\Omega_j}\phi_j|DU_j|^2\dd$.
The energy test and the localized Pohozaev identity give
\begin{align}
 I_j&=\int_{\Omega_j}\phi_jU_jh_j(U_j)\dd+o(1),
 \label{w:atom-energy}\\
 n\int_{\Omega_j}\phi_jK_j(U_j)\dd
 &\ge\frac{n-2}{2}I_j+o(1).
 \label{w:atom-pohoz}
\end{align}
For a boundary atom, the physical boundary term is
\[
 \frac12\int_{\partial\Omega_j}\phi_j
       (x-z_j)\cdot\nu_j\,(\partial_\nu U_j)^2\dS .
\]
Its sign is not prescribed. Since $z_j\in\partial\Omega_j$ and the
original domain is $C^2$, the rescaled curvature gives
$|(x-z_j)\cdot\nu_j|\le C_R\rho_j|x-z_j|^2$ on its fixed support.
Lemma~\ref{w:lem:rellich} bounds the squared normal trace there,
so the absolute value of this term is $O_R(\rho_j)\to0$.
For an interior atom the support avoids the physical boundary.
Thus \eqref{w:atom-pohoz} is in fact an equality up to $o(1)$,
without any convexity assumption. All other errors are controlled
by the vanishing annular energy and \eqref{w:shell-potential}.
The pointwise coercivity also gives
$U_jh_j(U_j)\ge qK_j(U_j)-C\varepsilon_j$.
Combining it with \eqref{w:atom-energy}--\eqref{w:atom-pohoz} yields
\[
 \left(q\frac{n-2}{2n}-1\right)I_j\le o(1)+C\varepsilon_j.
\]
The coefficient is positive, so the atom at $z$ is zero.
Every atom is excluded, thus $\mu=0$. Local measure compactness
then gives \eqref{w:vanish}. The argument applies to every subsequence
and therefore proves the assertion for the original sequence.
\end{proof}

\subsection{Boundary propagation of an initialized Morrey bound}\label{w:sec:propagation}
The normalization theorem gives the boundary counterpart of
Theorem~\ref{i:thm:epsilon}. It does not require preliminary
regularity of a boundary weak limit.

\begin{theorem}[Boundary scale propagation]\label{w:thm:propagation}
Fix $0<\gamma<1$, $d=n-2+2\gamma$, and a fixed sufficiently small
$r_0>0$. There is an integer $m_0$, depending only on these
choices and the fixed admissible data, such that the following holds.
For $a\in\partial\Omega$, write
$E_a(s)=\int_{\Omega\cap B_s(a)}|Du|^2\dd$.
If an admissible solution satisfies
\begin{equation}\label{w:init}
 E_a(s)\le s^d\qquad(r_0 2^{-m_0}\le s\le r_0),
\end{equation}
then the same estimate holds for every $0<s\le r_0$.
The integer $m_0$ is uniform in $a$ and the solution.
\end{theorem}
\begin{proof}
As in the interior propagation argument, it is enough to prove a
uniform one-step implication from $[r_02^{-m},r_0]$ to
$[r_02^{-m-1},r_0]$ for every sufficiently large $m$.
Otherwise choose $m_j\to\infty$, boundary centers $a_j$,
and solutions $u_j$ for which the estimate holds on
$[\rho_j,r_0]$, $\rho_j=r_02^{-m_j}$, but fails at some
$s_j\in[\rho_j/2,\rho_j]$. The normalization \eqref{w:norm}
satisfies, for every fixed $R\ge1$ and all large $j$,
\[
 \int_{\Omega_j\cap B_R}|DU_j|^2\dd\le R^d,
 \qquad
 \int_{\Omega_j\cap B_1}|DU_j|^2\dd>2^{-d}.
\]
The first statement is the good-scale bound at $\rho_jR$;
the second follows from failure at $s_j\ge\rho_j/2$.
They contradict Theorem~\ref{w:thm:norm}. Iteration proves the result.
\end{proof}

\begin{remark}[The role of the whole initial interval]
The statement still requires the finite interval \eqref{w:init}.
It neither starts from the mere fact $E_a(s)\to0$ nor starts from
a single unscaled small-energy bound. This distinction is essential
when using the theorem for a family of solutions.
\end{remark}

\section{Removal of the boundary points of the weak limit}
\label{c:sec:removal}
The remaining use of compactness concerns the original limit $u$,
not an assertion that the whole sequence is stable near a possible
blow-up point.

\begin{lemma}[Regularity away from finitely many boundary points]
\label{c:lem:offboundary}
For a subsequence in \eqref{c:old-compact}, there is a set
$S\subset\partial\Omega$, $\#S\le k$, such that $u$ is classical
up to the boundary locally on $\overline\Omega\setminus S$.
\end{lemma}
\begin{proof}
Extract on a countable basis of boundary caps so stability or
instability is eventual on each cap. Points with no eventually
stable neighborhood form a set of cardinality at most $k$, by
the disjoint-negative-directions argument.
On any compact patch away from this set, Theorem~\ref{c:thm:stable-cap}
and a smaller finite cover give uniform centered boundary Morrey
bounds for $u_j$. Boundary Poincar\'e and the interior stable
estimate on a ball of radius comparable to the distance to the
boundary yield $|u_j(x)|\le C\dist(x,\partial\Omega)^\gamma$
on a smaller patch. The reaction is bounded on its attained range,
so local elliptic boundary estimates give regularity there.
The same conclusion holds for the limit.
\end{proof}

\begin{lemma}[Removal of an isolated boundary point]\label{c:lem:remove}
Let $a\in S$. The weak limit $u$ is bounded near $a$, extends
continuously with value zero there, and is $C^1$ up to the boundary
in a neighborhood of $a$.
\end{lemma}
\begin{proof}
The finite index of $u$ implies stability in a sufficiently small
cap about $a$. Indeed, if no such cap were stable, negative test
functions could be chosen successively in disjoint shrinking boundary
annuli, contradicting finite index. Choose the cap to contain no other
point of $S$.

First we prove a Morrey bound centered at $a$. Put
$d=n-2+2\gamma$, with the choice in Theorem~\ref{c:thm:stable-cap}.
If $r^{-d}E_a(r)$ is unbounded near zero, choose outer record radii
$r_j\to0$ such that
\[
 T_j=r_j^{-d}E_a(r_j)\to\infty,
 \qquad s^{-d}E_a(s)\le T_j\quad(r_j\le s\le r_0).
\]
Such radii are obtained by maximizing on $[t_j,r_0]$ first and
then letting $t_j\downarrow0$ along a sequence of diverging values.
Set $A_j^2=r_j^{2-n}E_a(r_j)=r_j^{2\gamma}T_j$ and
$U_j(x)=u(a+r_jO_ax)/A_j$.
The energy on $B_1$ is one, the growth on larger fixed balls is
at most $L^d$, and $r_j/A_j\to0$. Lemma~\ref{lem:weak-normalized-availability} gives the
small-parameter conditions \eqref{c:sizes-general}. The global Green representation and the local
Rellich inequality from Lemma~\ref{c:lem:limit-flux} therefore give
Lemma~\ref{c:lem:compact} for this sequence, even though its boundary
center has not yet been regularized.

The geometric inequality is valid at this center by the inner-cutoff
argument following \eqref{c:geo}. Its flat form passes to the strong
energy limit. The same Liouville contradiction as before proves
\begin{equation}\label{c:center-bound}
 E_a(r)\le C_u r^{n-2+2\gamma}\qquad(0<r<r_0).
\end{equation}
Here the constant may depend on the particular weak limit, which is
sufficient for initializing the original compactness argument.

We need centered estimates at nearby boundary points as well.
Let $b\ne a$ be such a point and take $R=c|b-a|$ with fixed
small $c$, so $B_{2R}(b)$ misses $a$ and lies in the stable cap.
The limit is classical there by Lemma~\ref{c:lem:offboundary}.
From \eqref{c:center-bound},
$R^{2-n}E_b(2R)+R^2\le C_uR^{2\gamma}$.
The weak-limit assertion of Lemma~\ref{lem:weak-normalized-availability} gives
$E_b(s)\le C_u s^{n-2+2\gamma}$ for $s\le R$.
For $s>R$, the ball about $b$ lies in a comparable ball about $a$,
so \eqref{c:center-bound} gives the same estimate. Thus these Morrey
bounds hold uniformly over all nearby boundary centers.

For $x$ in a smaller cap, let $b$ be a nearest boundary point and
$t=\dist(x,\partial\Omega)$. Boundary Poincar\'e on $B_{2t}(b)$
and the stable interior estimate on $B_{t/2}(x)$ now give
$|u(x)|\le C_ut^\gamma+CMt^2$. Hence $u$ is bounded near $a$
and has zero continuous boundary value. The reaction is bounded
there; local boundary $W^{2,p}$ estimates, with zero trace, give
$u\in C^{1,\alpha}$ in a smaller cap. This removes the point.
\end{proof}

\section{Proofs of the global bounds}\label{sec:proof-global}
We now initialize boundary propagation and exclude an unbounded
sequence of positive maxima.

\begin{proof}[Proof of the $L^\infty$ assertion in
Theorem~\ref{thm:energy-compactness}]
If $\lambda\ge\lambda_0>0$, the torsion lower bound and
\eqref{i:eq:power}, tested in the equation, give
\[
 \lambda c\int_\Omega(u_+)^q
 \le\lambda\int_\Omega uf(u)+C\lambda
 =\int_\Omega|Du|^2+C\lambda.
\]
Thus a uniform energy bound also gives a uniform $L^q$ bound.
It suffices to prove the assertion under \eqref{eq:uniform-inputs}.

If the bound fails, take
a sequence with $\max u_j\to\infty$;
its negative part is already bounded. The compactness
\eqref{c:old-compact} gives a limit $u$. Lemmas~\ref{c:lem:offboundary}
and \ref{c:lem:remove} give $u\in C^1(\overline\Omega)$.

Fix $0<\gamma_1<1$ and $d_1=n-2+2\gamma_1<n$.
Choose a fixed small $r_0$ so that
$\int_{\Omega\cap B_s(a)}|Du|^2\le\tfrac14s^{d_1}$ for
every boundary center and $s\le r_0$. Choose the boundary
propagation integer $m_0$ of Theorem~\ref{w:thm:propagation} for this now fixed $r_0$.
Strong global gradient convergence initializes its entire finite
interval, simultaneously for all boundary centers:
\[
 \int_{\Omega\cap B_s(a)}|Du_j|^2
 \le2\int_{\Omega\cap B_s(a)}|Du|^2
       +2\|Du_j-Du\|_2^2\le s^{d_1},
 \quad r_02^{-m_0}\le s\le r_0,
\]
for all large $j$. Propagation gives this estimate at every smaller
scale. Let $x_j$ be positive maximum points and $t_j$ their boundary
distances. The interior bound forces $t_j\to0$. For
$w_j(y)=u_j(x_j+(t_j/2)y)$,
\[
 \int_{B_1}|Dw_j|^2\le Ct_j^{2\gamma_1}\to0,
 \qquad \int_{B_1}|w_j|\le Ct_j^{\gamma_1}\to0,
\]
by boundary Poincar\'e and the centered Morrey bound.
The reaction of $w_j$ is
$h_j=(t_j/2)^2\lambda_jf_j$. All these reactions belong to the
single compact family
\[
 \widehat{\mathcal H}
 =\{af:\ 0\le a\le\Lambda\operatorname{diam}(\Omega)^2,\
             f\in\mathcal K\}\subset C^1_{\rm loc}(\R).
\]
Its members are nondecreasing, have $h(0)\ge0$, satisfy the
same supercritical inequality, and have a uniform lower bound.
Also $w_j\ge-\mathsf D$ and $\int_{B_1}|w_j|\le1$ for large $j$.
Choose the interior propagation integer $m_1$ for these fixed
data and $\gamma_1$, and put $s_0=2^{-m_1}$.
Since $\int_{B_1}|Dw_j|^2\to0$, for all sufficiently large $j$
\[
 \int_{B_s}|Dw_j|^2\le\int_{B_1}|Dw_j|^2
 \le s_0^{d_1}\le s^{d_1}\qquad(s_0\le s\le1).
\]
Theorem~\ref{i:thm:epsilon} now applies with data independent of
$j$ and bounds $|w_j(0)|$, contradicting $u_j(x_j)\to\infty$.
\end{proof}

\begin{proof}[Proof of Theorem~\ref{thm:global}]
On the star-shaped domain, Theorem~\ref{i:thm:energy} provides
\eqref{eq:uniform-inputs} with $A_0$ depending only on the prescribed
data. The $L^\infty$ assertion just proved therefore applies and
gives the result.
\end{proof}

\begin{proof}[Proof of Corollary~\ref{cor:full-compactness}]
The $L^\infty$ bounds of Theorems~\ref{thm:global}
and~\ref{thm:energy-compactness} confine all attained values to a fixed
compact interval. Compactness of $\mathcal K$ in $C^1_{\rm loc}$
therefore bounds both $f$ and $f'$ on this interval, uniformly.
The right-hand sides $\lambda f(u)$ are uniformly bounded in
$L^\infty(\Omega)$. Global Dirichlet $W^{2,p}$ estimates, with
$p>n$, first give a uniform bound for $\|u\|_{C^1(\overline\Omega)}$.
Consequently $\lambda f(u)$ is uniformly Lipschitz on
$\overline\Omega$. Since the fixed $C^3$ boundary is $C^{2,\alpha}$
for every $\alpha<1$, global Schauder estimates yield the stated
$C^{2,\alpha}$ bound. Applying a bound with an exponent strictly
larger than zero and using compact embedding gives relative
compactness in $C^2(\overline\Omega)$.

For a convergent subsequence the equation and boundary condition pass
to the limit. The coefficients $\lambda_j f_j'(u_j)$ converge
uniformly. If the limit had $k+1$ independent negative directions,
their finite-dimensional span would remain negative for all large
$j$, contradicting the index bound. This proves the last assertion.
The same regularity argument proves the $C^2$ compactness asserted
in Theorem~\ref{thm:energy-compactness}.
\end{proof}

\section*{Declarations}

\noindent\textbf{Funding.} This research is funded by University of Economics and Law, Vietnam National University, Ho Chi Minh City, Vietnam.

\smallskip
\noindent\textbf{Conflict of interest.} The author declares that he has no conflict of interest.

\smallskip
\noindent\textbf{Data availability.} Data sharing is not applicable to this article, as no datasets were generated or analyzed during the current study.

\smallskip
\noindent\textbf{Use of AI tools.} AI-assisted tools were used during the preparation of the manuscript. The author reviewed and edited all AI-assisted output and takes full responsibility for the content of the work.

\Needspace{24\baselineskip}


\begin{thebibliography}{11}\raggedright
\bibitem{CFRS} X. Cabr\'e, A. Figalli, X. Ros-Oton, and J. Serra,
\emph{Stable solutions to semilinear elliptic equations are smooth up to
dimension 9}, Acta Math. \textbf{224} (2020), 187--252.
\bibitem{Cabre} X. Cabr\'e, \emph{H\"older regularity of stable solutions
to elliptic equations up to $\R^9$: full quantitative proofs},
Bull. Amer. Math. Soc. (N.S.) \textbf{63} (2026), 1--57,
\url{https://doi.org/10.1090/bull/1873};
arXiv:2205.11352v5, whose numbering we use,
\url{https://arxiv.org/abs/2205.11352v5}.
\bibitem{CabreRadial} X. Cabr\'e, \emph{Estimates controlling a function by only its radial
derivative and applications to stable solutions of elliptic equations},
Amer. J. Math., to appear; arXiv:2211.13033v6,
\url{https://arxiv.org/abs/2211.13033v6}.
\bibitem{Erneta} I. U. Erneta,
\emph{Boundary H\"older continuity of stable solutions to semilinear
elliptic problems in $C^{1,1}$ domains}, J. Reine Angew. Math.
\textbf{819} (2025), 231--264,
\url{https://doi.org/10.1515/crelle-2024-0084}.
\bibitem{FZ} A. Figalli and Y. Ru-Ya Zhang,
\emph{Uniform boundedness for finite Morse index solutions to
supercritical semilinear elliptic equations}, Comm. Pure Appl. Math.
\textbf{77} (2024), 3--36, \url{https://doi.org/10.1002/cpa.22132};
corrected arXiv version 3,
\url{https://arxiv.org/abs/2106.10959v3}.
\bibitem{GW} M. Gr\"uter and K.-O. Widman,
\emph{The Green function for uniformly elliptic equations},
Manuscripta Math. \textbf{37} (1982), 303--342,
\url{https://doi.org/10.1007/BF01166225}.
\bibitem{HZZ} L.-H. Huang, Y. Zhou, and W. Zou,
\emph{Interior regularity for stable solutions of semilinear elliptic
equations with sign-changing nonlinearities}, arXiv:2610.21641v1,
15 October 2026, \url{https://arxiv.org/abs/2610.21641v1}.
\bibitem{Krantz} S. G. Krantz,
\emph{Calculation and estimation of the Poisson kernel},
J. Math. Anal. Appl. \textbf{302} (2005), 143--148,
\url{https://doi.org/10.1016/j.jmaa.2004.08.010}.
\bibitem{Peng} F. Peng,
\emph{The boundedness of stable solutions to semilinear elliptic
equations with linear lower bound on nonlinearities}, Int. Math. Res.
Not. IMRN \textbf{2024}, no. 8, 6350--6373,
\url{https://doi.org/10.1093/imrn/rnad155}.
\bibitem{PZZ} F. Peng, Y. Ru-Ya Zhang, and Y. Zhou,
\emph{Interior H\"older regularity for stable solutions to semilinear
elliptic equations up to dimension 5}, Adv. Math. \textbf{503}
(2026), Part A, Article 111199,
\url{https://doi.org/10.1016/j.aim.2026.111199}.
\bibitem{Villegas} S. Villegas,
\emph{Lack of interior $L^q$ bounds for stable solutions to elliptic
equations}, arXiv:2603.20427v1,
\url{https://arxiv.org/abs/2603.20427v1}.
\end{thebibliography}
\end{document}